\documentclass[reqno]{amsart}
\usepackage[margin=1in]{geometry}
\usepackage{amsmath,amssymb,amsthm,mathtools}
\usepackage[hidelinks,hypertexnames=false]{hyperref}
\newcommand{\e}{\varepsilon} 
\renewcommand{\d}{\delta}
\newcommand{\g}{\gamma}
\newcommand{\mc}{\mathcal}

\newcommand{\N}{\mathbb{N}}
\newcommand{\Z}{\mathbb{Z}}
\newcommand{\C}{\mathbb{C}} 
\newcommand{\R}{\mathbb R}
\newcommand{\PP}{\mathbb P}
\newcommand{\TT}{\mathcal T}
\newcommand{\Part}{\mathcal P}
\newcommand{\st}{\widetilde s}
\newcommand{\bt}{\widetilde\beta}
\newcommand{\wt}{\widetilde\omega}
\newcommand{\EE}{E}
\newcommand{\supp}{\operatorname{supp}}
\newtheorem{theorem}{Theorem}
\newtheorem{corollary}{Corollary}
\newtheorem{proposition}{Proposition}[section]
\newtheorem{lemma}[proposition]{Lemma}
\theoremstyle{definition}
\newtheorem{definition}{Definition}[section]
\numberwithin{equation}{section}
\allowdisplaybreaks[1]

\title[Fractal square function estimates for the parabola]{Sharp $L^{2+2/s}$ square function estimates for the parabola with $s$-dimensional fractal directions}
\author{Iqra Altaf \and Dominique Maldague}
\date{}
\begin{document}

\begin{abstract}
We prove sharp square function estimates for the parabola, and other $C^3$ curves, under an Assouad covering condition on the directions of the canonical wave packets. For $1/2\le s\le 1$, suppose that in every arc of length $\rho$, the directions occupy $O((\rho/r)^s)$ arcs of length $r$ whenever $R^{-1/2}\le r\le\rho\le 1$. The sharp exponent range is $2\le p\le 2+2/s$, up to $C_\e R^\e$ losses. 
\end{abstract}

\maketitle

\section{Introduction}
Let $\mc{P}$ denote the truncated parabola $\mc{P}=\{(t,t^2):|t|<1\}$. For $R\in 4^\N$, let $\Theta$ be a collection of subarcs of $\mc{P}$ of length $R^{-1/2}$ lying over dyadic intervals. For each $\theta$, let $f_\theta:\R^2\to\C$ be a Schwartz function with Fourier support in the $R^{-1}$-neighborhood of $\theta$. How does the distribution of these directions $\theta$ determine the range of $p$ for which a square function estimate holds for $f=\sum_{\theta\in\Theta}f_\theta$? 

The classical $L^4$ square function estimate of Cordoba states that 
\begin{equation}\label{cordoba}\int_{\R^2}|\sum_{\theta\in\Theta}f_\theta|^4\lesssim \int_{\R^2}\big(\sum_{\theta\in\Theta}|f_\theta|^2\big)^2, \end{equation}
in which $\lesssim$ suppresses a dimensional constant. This inequality is a measure of square root cancellation, or random, behavior of $\sum_{\theta\in\Theta}f_\theta$. Heuristically, we expect cancellation because the restricted Fourier support of each $f_\theta$ forces a wave packet structure in which $|f_\theta|$ stays relatively constant on long, thin tubes whose direction is determined by $\theta$. Distinct $\theta$ determine different directions, and wave packets from distinct $f_\theta$ do not overlap for too long, leading to cancellation between the summands. Fourier restriction theory seeks to measure this behavior with various inequalities, like restriction theorems, square function estimates, and decoupling. The most classical is square function estimates. 

\vspace{2mm}
\noindent\textbf{Direction hypothesis:} Let $0\le s\le 1$ and $0<\d<1$, $\d\in 2^\Z$. Let $\Theta$ be a collection of $\d$-arcs. For $\delta\le r\le 1$ and any dyadic interval $I\subset[-1,1]$, let $N_r(\Theta,I)$ denote the number of $r$-arcs which contain an element of $\Theta$. We call $\Theta$ $(s,\d)$-Assouad with constant $C$ if  
\[ N_r(\Theta,I)\le C(\rho/r)^s\qquad \text{for all}\quad \delta\le r\le \rho\le 1 \] 
and for all arcs $I$ of length $\rho$.

\begin{theorem}\label{mainsq} Let $1/2\le s\le 1$ and $R\in 4^\N$. Suppose that $\Theta$ is $(s,R^{-1/2})$-Assouad. Then for any Schwartz functions $f_\theta:\R^2\to\C$ satisfying $\supp\widehat{f_\theta}\subset\mc{N}_{R^{-1}}(\theta)$, 
\begin{equation}\label{maineqn} \int_{\R^2}|\,\,\sum_{\theta\in\Theta}f_\theta\,\,|^{2+\frac{2}{s}}\lesssim_{s,\e}\d^{-\e}\int_{\R^2}|\,\,\sum_{\theta\in\Theta}|f_\theta|^2\,\,|^{1+\frac{1}{s}} . \end{equation}
\end{theorem}
\vspace{2mm}
\noindent\textbf{Sharpness:} The exponent $p_s=2+\frac{2}{s}$ is sharp. Indeed, take $\Theta$ to be an $s$-Cantor subset of the parabola at resolution $R^{-1/2}$. If each $f_\theta$ consists of a single height $1$ wave packet of dimensions $R^{1/2}\times R$ centered at the origin, unimodularly scaled so that $|\sum_{\theta\in\Theta}f_\theta(x)|\sim R^{s/2}$ for $|x|<1/100$, then $\int|\sum_{\theta\in\Theta}f_\theta|^p\gtrsim R^{sp/2}$. The right hand side is essentially the sum of evenly spaced indicator functions of rectangles, which may easily seen to be approximated by $\int|\sum_{\theta\in\Theta}|f_\theta|^2|^{p/2}\sim RR^{sp/4}+R^{s/2}R^{3/2}$. Together, this example forces $p\le 2+2/s$.

\medskip\noindent
\textbf{The role of the Assouad hypothesis.}
The Assouad covering condition has a natural geometric
characterization. Up to $R^\epsilon$ losses, it is both
necessary and sufficient for the wave envelope incidence
estimate underlying our argument. The necessity follows
from the freedom to choose the widths of the wave packets
in each of the prescribed directions. We explain this
connection in the discussion of our proof strategy below.

\subsection{Related problems}

\paragraph{Fourier decay of Frostman measures.}
A closely related problem concerns the extent to which one
expects square root cancellation in the Fourier transform
of a fractal measure on the parabola. Let $0<s\leq 1$ and
let $\mu$ be a probability measure supported on $\mc{P}$
satisfying the $s$-Frostman condition
\[
 \mu(B(x,r))\lesssim r^s,\qquad 0<r\leq 1.
\]
The sharp range of exponents for which one expects
\begin{equation}\label{eq:frostman-cancellation}
 \int_{B_R}|\widehat\mu|^p
 \lesssim_\epsilon R^{2-sp/2}
\end{equation}
is $2\leq p\leq\min\{6,2+2/s\}$. This problem was studied
by Orponen~\cite{O23} and Orponen, Puliatti and
Py\"or\"al\"a~\cite{OPP25}, among others
\cite{DD24,Y24,DW25,DO25,OWY26}. Very recently, Zhao and
Zhao~\cite{ZZ} announced a resolution in the full range.

As an application of our multiscale square function estimate,
we obtain \eqref{eq:frostman-cancellation} under the additional
hypothesis
\[
 \dim_{\mathrm A}(\supp\mu)\leq\max\{1/2,s\}.
\]
In particular, this applies to all $s$-Ahlfors--David regular
measures on the parabola.

It is interesting how naturally the Frostman condition
interacts with our square function estimate. Each square
function on the right hand side of \eqref{mainf} involves
a pair of complementary scales
\[
 \gamma\subset\tau,\qquad
 \ell(\gamma)\ell(\tau)=R^{-1}.
\]
Writing $\mu_\gamma=\mu|_\gamma$, we have the pointwise bound
\[
 \sum_{\gamma\subset\tau}|\widehat{\mu_\gamma}|^2
 \leq\sum_{\gamma\subset\tau}\mu(\gamma)^2
 \leq\mu(\tau)\max_{\gamma\subset\tau}\mu(\gamma)
 \lesssim \ell(\tau)^s\ell(\gamma)^s=R^{-s}.
\]
Thus, independently of the choice of complementary scales,
estimating $p/2-1$ factors pointwise and using local $L^2$
orthogonality for the remaining factor gives precisely
\[
 (R^{-s})^{p/2-1}R^{2-s}=R^{2-sp/2}.
\]
We give the short argument in Corollary~\ref{FourierDecay}.

\paragraph{Three-fold sumsets.}
Since $|\widehat\mu|^6=|\widehat{\mu*\mu*\mu}|^2$,
sixth moment estimates have a natural interpretation in
terms of the dimension of sumsets. As a further consequence
of our square function estimate, we obtain
\[
 \dim_{\mathrm H}(K+K+K)\geq\min\{3s,1+s\}
\]
for compact subsets $K$ of the parabola with
$\dim_{\mathrm H}K=s$ and
$\dim_{\mathrm A}K\leq\max\{1/2,s\}$
(see Corollary~\ref{Sumset}). This bound for $s\leq 1/2$ was established by Orponen and Shemerkin for AD-regular sets in~\cite{OS}. This dimension bound was
established in full generality in~\cite{ZZ}.

\subsection{Proof strategy: from incidence estimates to square function estimates via wave envelopes}

The main significance of this work is identifying a purely incidence geometry inequality which may be upgraded to an oscillatory estimate via a new stopping time algorithm. Our approach is flexible enough to prove sharp estimates for $p_s=2+\frac{2}{s}$, which is not generally an integer, let alone even. 

Our argument also reproves Cordoba's $L^4$ square function without using Plancherel's theorem (except locally, which is a tool that applies when working with all exponents $p$). We explain the idea of the stopping time algorithm in this $s=1$, $p=4$ context, and then explain the adaptation to $(s,R^{-1/2})$-Assouad directions. We will take significant technical liberties here, especially ignoring Schwartz tails, to explain the main ideas.

\subsubsection{A wave envelope version of the square function estimate}
\label{sec:short-envelope-intuition}

Write $f=\sum_\theta f_\theta$, where the $\theta$ are the canonical arcs of
the parabola of length $\ell(\theta)=R^{-1/2}$. We explain how to pass from an
incidence estimate for the $R^{1/2}\times R$ tubes to an estimate for
$\int_{Q_R}|f|^4$. We will ignore Schwartz tails and dyadic rounding in
this discussion.

For each $\theta$, $|f_\theta|^2$ is roughly constant on translates of $R^{1/2}\times R$ tubes in orientation $(-2c_\theta,1)$, where $(c_\theta,c_\theta^2)$ is the initial point of $\theta$ (this is what we mean henceforth when we say \emph{in direction $\theta$}). The incidence estimate we use is
\begin{equation}\label{eq:se-incidence}
 \int_{Q_R}\Big(\sum_\theta |f_\theta|^2 \Big)^2
 \ \lesssim\ \sum_I\sum_{V\in\mathcal V_R(I)}
 |V|\Big(\frac1{|V|}\int_V\sum_{\theta\subset I}|f_\theta|^2\Big)^2
 =:\mathcal W_R(f).
\end{equation}
Here $R^{-1/2} \le \ell(I)\le 1$ and the $V$ tile space by $R\ell(I) \times R$
envelopes in direction $I$. For this simplified discussion, it suffices to consider $V$ which intersect $Q_R$. The inequality \eqref{eq:se-incidence} is also approximate equality because
\begin{align*}
\sum_I\sum_{V\in\mathcal V_R(I)}
 |V|\Big(\frac1{|V|}\int_V\sum_{\theta\subset I}|f_\theta|^2\Big)^2&\le \sum_I\sum_{V\in\mathcal V_R(I)}
 \int_V\Big(\,\sum_{\theta\subset I}|f_\theta|^2\Big)^2    \\
 &\le \sum_I \int_{10Q_R}\Big(\sum_{\theta\subset I}|f_\theta|^2\Big)^2 \\
 &\le \int_{10Q_R}\Big(\sum_{\theta}|f_\theta|^2\Big)^2, 
\end{align*}
which is the left hand side of \eqref{eq:se-incidence} on a controlled dilate of $Q_R$. Thus it suffices to replace the right hand side of the square function we seek by the right hand side of \eqref{eq:se-incidence}.

\subsubsection{The multi-scale constant and a decomposition of $f$}

Let $D(R)$ denote the best constant in
$\int_{Q_R}|f|^4\le D(R)\mathcal W_R(f)$, where $\mc{W}_R(f)$ is the wave envelope square function expression of $f$ defined in \eqref{eq:se-incidence}. A bound $D(R)\lesssim_\varepsilon R^\varepsilon$ implies the desired square
function estimate.

The idea of our stopping time algorithm is to decompose $f=\sum_W f_W$, in which $R^{1/2}\le W\le R^{1-\e}$ and there are $\lesssim (\log R)$ many summands. We ask that for the summand $f_W$, after applying $D(W)$ on $W$-cubes, the properties of $f_W$ allow us to bound $\sum_{Q_W\subset W_R}\mc{W}_{W}(\left.f_W\right|_{Q_W})$ by a controlled factor of $\mc{W}_R(f)$, with no additional induction, or appeal to the multi-scale constant. This leads to a multi-scale inequality of the form 
\[ D(R)\le C_\eta R^\eta \max_{R^{1/2}\le W\le R^{1-\e}} D(W) ,\]
which, for suitable $\eta=\eta(\e)$, may be iterated to obtain $D(R)\lesssim_\e R^{o_\e(1)}$. 

\medskip\noindent
\textbf{What do we want from $f_W$?}
Imagine that we have written
\[
 f=\sum_{R^{1/2}\le W<R} f_W,\qquad
 f_W=\sum_\theta f_{W,\theta},\qquad |f_{W,\theta}|\le |f_\theta|,
\]
in such a way that we can apply induction to $f_W$ on each square $Q_W$
of side length $W$. Which terms out of induction cause a problem?

Fix $W$. The new canonical arcs $\gamma$ have length $W^{-1/2}$. Applying the multi-scale constant on $Q_W$ yields terms of the form
\[ \frac1{|V|}\Big(\int_V\sum_{\gamma\subset I}|f_{W,\gamma}|^2\Big)^2\]
in which $I$ is an arc of length $W^{-1/2}\le \ell(I)\le 1$ and $V$ is a $W\ell(I)\times W$ envelope intersecting $Q_W$ in orientation $I$. We use the width of $V$ further
decompose each $\gamma$ into arcs $\tilde{\g}$ of length $(W\ell(I))^{-1}$, stopping
at $R^{-1/2}$. By local $L^2$ orthogonality (ignoring Schwartz tails) and then Cauchy-Schwarz,
\[
 \frac1{|V|}\Big(\int_V\sum_{\gamma\subset I}|f_{W,\gamma}|^2\Big)^2
 \lesssim \frac1{|V|}\Big(\int_V\sum_{\tilde{\g}\subset I}|f_{W,\tilde{\g}}|^2\Big)^2
 \le \int_V\Big(\sum_{\tilde{\g}\subset I}|f_{W,\tilde{\g}}|^2\Big)^2.
\]
Here $f_{W,J}=\sum_{\theta\subset J}f_{W,\theta}$ for any arc $J$.
Since we use the same $f_W$ on every $Q_W$, summing over $V$ and
$Q_W$ gives
\begin{equation}\label{eq:se-output}
 \int_{Q_R}|f_W|^4
 \lesssim D(W)\sum_I\int_{Q_R} \Big(\sum_{\substack{\tilde{\g}\subset I\\ \ell(\tilde{\g})=\max\{R^{-1/2},(W\ell(I))^{-1}\}}}
 |f_{W,\tilde{\g}}|^2\Big)^2,
\end{equation}
where the sum is over all $I$ with $W^{-1/2}\le \ell(I)\le 1$. Our goal now is to bound the right hand side by a controlled factor of $D(W)\mc{W}_R(f)$. 

If $W\ell(I)\ge R^{1/2}$, then $\tilde{\g}=\theta$ and so
\eqref{eq:se-incidence} suffices. Otherwise, we study collections of $I\subset\tau$ where $W\ell(\tau)=R^{1/2}$. There is a \emph{short wave envelope} $U_\tau$ of dimension $R^{1/2}\times W$ in orientation $\tau$ which contains translated copies of the thinner envelopes $V$ corresponding to $I\subset \tau$. From the right hand side of \eqref{eq:se-output}, focus on the expression
\begin{equation}\label{eq:b}
\sum_{I\subset\tau}\sum_{U_\tau}\int_{U_\tau}\Big(\sum_{\tilde{\g}\subset I}|f_{W,\tilde{\g}}|^2\Big)^2, 
\end{equation}
where $Q_R$ has been covered by short envelopes $U_\tau$. We will define $f_{W}$ precisely based on its behavior on these short $R^{1/2}\times W$ envelopes. The relationship between the relevant arcs is: 
\begin{equation}\label{eq:se-pair}
 \theta\subset \tilde{\g}\subset I\subset\tau,\qquad
 \ell(\tilde{\g})\ell(I)=\frac1W=R^{-1/2}\ell(\tau).
\end{equation}

Fix $\ell(I)\in [W^{-1/2},R^{1/2}/W]$, $\tau$ with $\ell(\tau)=R^{1/2}/W$, and $U=U_\tau$. Since $\ell(\tau)=R^{1/2}/W$, intuition from the uncertainty principle says that $\sum_{\theta\subset J}|f_\theta|^2$ is roughly constant on $U$ for any $J\subset \tau$. Let $E_J(U)$ denote 
\[
 E_J(U):=\Big\|\sum_{\theta\subset J}|f_\theta|^2\Big\|_{L^\infty(U)}. 
\]
If the canonical wave packets making up the $f_\theta$ are normalized to have height $1$, then $E_J(U)$ essentially counts the number of $\theta\subset J$ which have a wave packet passing through $U$. We always use the energies of the \emph{original} $f_\theta$'s (rather than of pruned $f_\theta$).

Note that by local $L^2$ orthogonality on $U$,
\[
 \sum_{I\subset\tau}\int_U\sum_{\tilde{\g}\subset I}|f_{W,\tilde{\g}}|^2
 \lesssim \int_U\sum_{\theta\subset\tau}|f_{W,\theta}|^2
 \lesssim |U| E_\tau(U).
\]
Thus if we also had a pointwise bound 
\begin{equation}\label{eq:se-peak}
 \sum_{\tilde{\g}\subset I}|f_{W,\tilde{\g}}(x)|^2
 \lesssim (R/W)^\eta E_\tau(U)
 \qquad (x\in U),
\end{equation}
where $\eta>0$ may be
taken arbitrarily small, we could bound \eqref{eq:b} by  
\[ \sum_\tau\sum_U|U|(R/W)^\eta E_\tau(U)^2\lesssim (R/W)^\eta \sum_\tau\sum_U\int_U\Big(\sum_{\theta\subset\tau}|f_\theta|^2\Big)^2 \lesssim (R/W)^\eta\int_{Q_R}\Big(\sum_\theta|f_\theta|^2\Big)^2.  \]
Applying \eqref{eq:se-incidence} then leads to the desired $(R/W)^\eta$ factor of $\mc{W}_R(f)$. It remains to guarantee \eqref{eq:se-peak}.

\medskip\noindent
\textbf{When is $W$ good?}
Fix $\theta\subset\tau$ and write $E_J=E_J(U)$. We say that $W$ is \emph{good for $\theta$ on $U$} if either
\begin{equation}\label{eq:se-small}
 E_\theta\le (R/W)^\eta\,\frac{E_\tau}{R^{1/2}\ell(\tau)}
\end{equation}
or
\begin{equation}\label{eq:se-test}
 \boxed{\quad E_{\tilde{\g}} E_I \le (R/W)^\eta E_\tau E_\theta
 \quad\text{for every pair } \theta\subset\tilde{\g}\subset I\subset\tau
 \text{ in \eqref{eq:se-pair}}.\quad}
\end{equation}
Otherwise $W$ is \emph{bad for $\theta$ on $U$}. The first condition is a nondegeneracy condition which guarantees we only test \eqref{eq:se-pair} on the appropriately active $\theta$. 

\medskip\noindent
\textbf{Why do the good envelopes suffice?}
Suppose we keep only the good envelopes in forming $f_{W,\theta}$. Then, beginning from the left hand side of \eqref{eq:se-peak}, we obtain 
\begin{align*}
\sum_{\tilde{\g}\subset I} |f_{W,\tilde{\g}}(x)|^2&\le \sum_{\tilde{\g}\subset I}(\#\theta\subset\tilde{\g})^2(R/W)^\eta\frac{E_\tau}{R^{1/2}\ell(\tau)}+(R/W)^\eta\frac{E_\tau}{E_I} \sum_{\tilde{\g}\subset I}\Big(\sum_{\theta\subset\tilde{\g}}\frac{E_\theta}{\sqrt{E_{\tilde{\g}}}}\Big)^2 \\
&\le R^{1/2}\ell(I)R^{1/2}\ell(\tilde{\g})(R/W)^\eta\frac{E_\tau}{R^{1/2}\ell(\tau)}+(R/W)^\eta\frac{E_\tau}{E_I} \sum_{\tilde{\g}\subset I}\Big(\sqrt{E_{\tilde{\g}}}\Big)^2 \\
&\lesssim (R/W)^\eta E_\tau .
\end{align*}
Here we used that $\sum_{\theta\subset\tilde{\g}}E_\theta=E_{\tilde{\g}}$, which follows from a locally constant heuristic that can be made rigorous using averaging.  
\medskip\noindent
\textbf{Selecting $W$ by pruning a partition of unity.}
For each $\theta$, follow its dyadic ancestors
\[
 \theta=\tau_0\subset\tau_1\subset\cdots\subset\tau_M=[0,1],
 \qquad \ell(\tau_j)=2^j R^{-1/2},\qquad W_j=2^{-j}R,
 \qquad 2^M=R^{1/2}.
\]
As the arcs grow, the envelopes get shorter. We start at
$m=\lceil c_\eta M\rceil$, where $c_\eta>0$ is small, so that even
the first choice of $W$ gives a gain in the induction.

At step $j$, take a smooth nonnegative partition of unity
$\sum_{U_{\tau_j}}\psi_{U_{\tau_j}}=1$ adapted to the
$R^{1/2}\times W_j$ envelopes in direction $\tau_j$, with Fourier
supports in the corresponding dual rectangles. Split the partition as
\[
 1=G_{j,\theta}+B_{j,\theta}
 =\sum_{U_{\tau_j}\ {\rm good\ for}\ \theta}\psi_{U_{\tau_j}}
 +\sum_{U_{\tau_j}\ {\rm bad\ for}\ \theta}\psi_{U_{\tau_j}}.
\]
Put the good part of what remains into $f_{W_j,\theta}$ and pass the
bad part on to the next scale. Explicitly, for $m\le j<M$, set
\begin{equation}\label{eq:se-first}
 \boxed{\displaystyle
 f_{W_j,\theta}=G_{j,\theta}
       \Big(\prod_{k=m}^{j-1} B_{k,\theta}\Big) f_\theta,
 \qquad f_{W_j}=\sum_\theta f_{W_j,\theta}.}
\end{equation}
At $W_M=R^{1/2}$ take the entire remainder
$f_{W_M,\theta}=(\prod_{k=m}^{M-1}B_{k,\theta})f_\theta$.
Then $f=\sum_{j=m}^M f_{W_j}$ exactly and
$|f_{W_j,\theta}|\le |f_\theta|$. We will see that the remainder also
satisfies \eqref{eq:se-peak}.

The order of the pruning matters. Only cutoffs for envelopes of length
at least $W_j$ enter $f_{W_j,\theta}$. In the direction normal to
$\theta$ the total Fourier enlargement is
$O(\sum_{k=m}^j W_k^{-1})=O(W_j^{-1})$, since
$R^{-1/2}\ell(\tau_k)=W_k^{-1}$. In the tangential direction it is
$O(R^{-1/2}\log R)$, much smaller than $W_j^{-1/2}$. Thus we can apply
induction at scale $W_j$, allowing logarithmic losses in the local
orthogonality estimates.

\medskip\noindent
\textbf{Guaranteeing good $W$.}
Fix $\theta$ and $x$, and consider the energies of the original
wave packets passing through $x$. Normalize $E_\theta=1$.
Suppose for a contradiction that every available scale is
bad. In particular, failure of \eqref{eq:se-small} gives
\[
 1\le E_{\tau_j}\le 2^j \qquad (m\le j\le M).
\]

We begin with the largest arc $\tau_M$. Since the complementary
pairs through $\theta$ are precisely $\tau_i$ and $\tau_{M-i}$,
failure of \eqref{eq:se-test} gives
\[
 E_{\tau_i}E_{\tau_{M-i}}>2^{\eta M}E_{\tau_M}
\]
for some $i$. Now apply the same argument to \emph{both} factors
on the left hand side. We obtain four factors whose product is
larger than
\[
 2^{\eta i}2^{\eta(M-i)}E_{\tau_i}E_{\tau_{M-i}}
 >2^{2\eta M}E_{\tau_M}.
\]
The important observation is that each time we replace one
factor by two, the sum of the generation indices is preserved.
Thus each round of failures gains another factor of $2^{\eta M}$.

After $k$ rounds we obtain
\[
 2^{k\eta M}E_{\tau_M}
 <\prod_{\ell=1}^{2^k}E_{\tau_{j_\ell}}
 \le \prod_{\ell=1}^{2^k}2^{j_\ell}
 =2^M,
\]
which is impossible once $k\eta\ge1$.

It remains to check that we do not run out of scales.
Whenever \eqref{eq:se-test} fails at generation $j$, monotonicity
of the energies gives
\[
 \min\{E_{\tau_i},E_{\tau_{j-i}}\}>2^{\eta j}.
\]
Provided $\eta j\ge m$, both energies therefore exceed
$E_{\tau_m}$, and hence both $i$ and $j-i$ exceed $\eta j$.
Thus we can perform $k=\lceil1/\eta\rceil$ rounds by choosing
$c_\eta$ sufficiently small that $m\le\eta^k M$.

This proves that some $W$ is good. Recall that in the actual
pruning algorithm we simply stop at the first good scale.
In particular, any portion of $f_\theta$ which survives until
$W=R^{1/2}$ must be good at this last scale.\footnote{To account
for Schwartz tails, run the existence argument with $\eta/2$
in place of $\eta$. The resulting slack guarantees that all
nearby envelopes are good with exponent $\eta$.}

\medskip\noindent
\textbf{Closing the induction.}
We have now constructed the decomposition $f=\sum_W f_W$
that we asked for. Indeed, the definition of good guarantees
\eqref{eq:se-peak}, so by the argument following
\eqref{eq:se-peak}, we have
\[
 \int_{Q_R}|f_W|^4
 \lesssim (\log R)^{O(1)}D(W)(R/W)^\eta\mathcal W_R(f).
\]
Since there are only $O(\log R)$ choices of $W$, we obtain
\[
 D(R)\lesssim_\eta (\log R)^{O(1)}
 \max_{R^{1/2}\le W\le R^{1-c_\eta/2}}
 (R/W)^\eta D(W).
\]
Notice that we have only paid a small power of the ratio
of the two scales. Taking $\eta=\varepsilon/2$, the inductive
hypothesis gives
\[
 (R/W)^\eta D(W)
 \le C_\varepsilon R^\varepsilon (W/R)^{\varepsilon/2}
 \le C_\varepsilon R^\varepsilon R^{-c_\eta\varepsilon/4}.
\]
This leaves room to absorb the logarithmic losses and closes
the induction.

\medskip\noindent
\textbf{What changes for Assouad directions?}
Suppose now that the directions are $(s,R^{-1/2})$-Assouad
and write $q=p_s/2=1+1/s$. The first difficulty is that we
can no longer prove the analogue of \eqref{eq:se-incidence}
by simply counting pairwise intersections of tubes. This is
precisely where we use our incidence theorem, which gives
\[
 \int_{Q_R}\Big(\sum_\theta |f_\theta|^2\Big)^q
 \lesssim_\nu R^\nu
 \sum_I\sum_{V\in\mathcal V_R(I)}
 |V|\Big(\frac1{|V|}\int_V
 \sum_{\theta\subset I}|f_\theta|^2\Big)^q
\]
for arbitrarily small $\nu>0$ (see the proof of
Proposition~\ref{squarefunction} through
\eqref{SmallertoBiggerTubes}).

\medskip\noindent
\textbf{Role of the Assouad hypothesis.} In fact, the above incidence estimate forces the Assouad
covering condition, up to $R^\epsilon$ losses. The key
observation is that we are free to choose the widths of
the wave packets in each direction.

Fix $R^{-1/2}\le r\le\rho\le1$ and an arc $I_0$ of length
$\rho$. Choose one $\theta$ from each of the
$M=N_r(\Theta,I_0)$ occupied $r$-arcs in $I_0$. For each
such $\theta$, take a single wave packet of height one
and dimensions $Rr\times R$ centered at the origin.
This is permissible since $(Rr)^{-1}\le R^{-1/2}$.
All $M$ wave packets overlap on a rectangle of dimensions
$Rr\times Rr/\rho$, so the left hand side is at least
\[
 M^q R^2r^2/\rho.
\]

Consider the average multiplicity on a wave envelope $V$
corresponding to an arc $I$ of length $L$. If $L\le r$,
then $I$ contains at most one chosen direction. If $L>r$,
then $I$ contains at most $L/r$ chosen directions, but
each wave packet occupies at most an $r/L$ fraction of $V$.
In either case,
\[
 \frac1{|V|}\int_V\sum_{\theta\subset I}|f_\theta|^2
 \lesssim 1.
\]
Thus at each scale the sum of the wave envelope terms is
bounded by the total area of the wave packets. Comparing
the two sides gives
\[
 M^q R^2r^2/\rho
 \lesssim_\nu R^\nu(\log R)MR^2r.
\]
Recalling that $q=1+1/s$, we obtain precisely
\[
 N_r(\Theta,I_0)\lesssim_\epsilon
 R^\epsilon(\rho/r)^s.
\]

\medskip\noindent
\textbf{Adapting the stopping time.} The stopping time requires no modification.
Indeed, writing
$X_I=\sum_{\tilde{\g}\subset I}|f_{W,\tilde{\g}}|^2$,
we simply estimate
\[
 \sum_{I\subset\tau}\int_U X_I^q
 \le \Big(\max_{I\subset\tau}
 \|X_I\|_{L^\infty(U)}\Big)^{q-1}
 \sum_{I\subset\tau}\int_U X_I
 \lesssim (R/W)^{\eta(q-1)}|U|E_\tau(U)^q.
\]
We still use local $L^2$ orthogonality for one factor and
the pointwise estimate for all remaining factors. In particular,
it does not matter whether $q$ is an integer.

The resulting induction closes exactly as before, first
choosing $\eta$ so that $\eta(q-1)=\varepsilon/2$, and then
choosing $\nu$ sufficiently small depending on $\eta$ and
$\varepsilon$.


\medskip\noindent
\textbf{Funding.}
This material is based upon work supported by the National Science Foundation under Award No.~2556201 to the second
author.

\medskip\noindent
\textbf{Use of AI.}
AI was used to check technical details of the proofs, refine arguments, and assist with exposition. The main mathematical ideas in this paper are due to the authors.

\section{Notation and main results}

Let $\PP=\{(\xi,\xi^2):0\leq\xi\leq1\}$. We identify an arc of $\PP$ with its projection onto the $x$-axis, and its length means the length of that interval. Let $\Part_t$ denote the dyadic partition into arcs of length $t$. 

We write $A\lesssim_\epsilon B$ if, for every $\epsilon>0$, $A\leq C_\epsilon R^\epsilon B$ at scale $R$. We use $\lesssim$ for an inequality with a constant independent of the scale.

For a ball $B_R$ with centre $c$, let $W_{B_R}$ be a smooth nonnegative weight comparable to $(1+|x-c|/R)^{-A}$, where $A$ is sufficiently large. For a rectangle $T$, $W_T$ and $\omega_T$ have similar rapid decay outside of $T$.
\begin{definition}[Assouad dimension]
For a bounded set $K$, let $N_r(K)$ be the least number of balls of radius $r$ needed to cover $K$. Its Assouad dimension is
$$
 \dim_{\mathrm A}K=\inf\left\{u:\text{there is }C_u\text{ such that }
 N_r(K\cap B(x,\rho))\leq C_u(\rho/r)^u
 \text{ for }x\in K,\ 0<r\leq\rho\leq1\right\}.
$$
\end{definition}
In particular, $\dim_{\mathrm A}K\leq\st$ means that, for every $\eta>0$, we have
\begin{equation}\label{assouad-counting}
 \#\{I_r\subset I_\rho:I_r\cap K\ne\varnothing\}
 \leq C_{\eta,K}(\rho/r)^{\st+\eta},\qquad 0<r\leq\rho\leq1,
\end{equation}
where the constant $C_{\eta,K}$ is independent of $R$.\par
Let $f=\sum_\gamma f_\gamma$, where $\gamma$ ranges over the $R^{-1}$-arcs, and each $\widehat f_\gamma$ is a Schwartz function, supported in the corresponding $R^{-1}\times R^{-1}$ cap, or a fixed enlargement of it. Put
$$
 f_I=\sum_{\gamma\subset I}f_\gamma.
$$
An arc is active if it contains a nonzero $R^{-1}$-arc. 

For a region $\Omega$, define
\begin{equation}\label{Notation1}
\EE_f(t,\Omega)=\int_\Omega\left(\sum_{I\in\Part_t}|f_I|^2\right)^{p/2},\qquad
 \EE_f(t,W_\Omega)=\int W_\Omega\left(\sum_{I\in\Part_t}|f_I|^2\right)^{p/2}.
\end{equation}
For $R^{-1/2}\leq L\leq1$, put
\begin{equation} \label{Notation2}
 S_f(R,L,\Omega)=\sum_{\tau\in\Part_L}\int W_\Omega
 \left(\sum_{\substack{\gamma\subset\tau\\|\gamma|=(RL)^{-1}}}|f_\gamma|^2\right)^{p/2},
 \qquad M_f(R,\Omega)=\sum_{\substack{L\ {\rm dyadic}\\R^{-1/2}\leq L\leq1}}S_f(R,L,\Omega).
\end{equation}
In particular,
$$
 S_f(R,R^{-1/2},\Omega)=\sum_{|\theta|=R^{-1/2}}\int W_\Omega|f_\theta|^p,\qquad
 S_f(R,1,\Omega)=\int W_\Omega\left(\sum_{|\gamma|=R^{-1}}|f_\gamma|^2\right)^{p/2}.
$$
The exponent $p$ is fixed when these quantities are used.
\begin{theorem}\label{maintheorem}
Let $0<s\leq1$, $\st=\max\{1/2,s\}$ and $p(s)=2+2/\st$. Let $K\subset\PP$ be compact with $\dim_{\mathrm A}K\leq\st$. Suppose that $f=\sum_\gamma f_\gamma$ has Fourier support in $N_{R^{-1}}(K)$. For
$$
 |\gamma_k|=2^{-k}R^{-1/2},\qquad |\tau_k|=2^kR^{-1/2},
$$
and every $2\leq p\leq p(s)$, we have
\begin{equation}\label{mainf}
 \|f\|_{L^p(B_R)}^p\lesssim_\epsilon
 \sum_{k=0}^{\log_2 R^{1/2}}\sum_{\tau_k}\int W_{B_R}
 \left(\sum_{\gamma_k\subset\tau_k}|f_{\gamma_k}|^2\right)^{p/2}
 =M_f(R,B_R).
\end{equation}
More generally, $\EE_f(t,B_R)\lesssim_\epsilon M_f(R,B_R)$ for $R^{-1}\leq t\leq1$. The constants may depend on $p$, $K$(through its Assouad covering constants) and $\epsilon$, but they are independent of $R$.
\end{theorem}

As an immediate corollary, we have the following Fourier decay estimate.

\begin{corollary}[Fourier decay]\label{FourierDecay}
Let $K\subset\PP$ be compact, and suppose that
$$
 s=\dim_{\mathrm H}K>0,\qquad \dim_{\mathrm A}K \leq \max\{1/2,s\}.
$$
If $\mu$ is an $s$-Frostman probability measure supported on $K$, that is,
$$
 \mu(B(x,r))\leq C_\mu r^s,\qquad x\in\mathbb R^2,\quad0<r\leq1,
$$
then the Fourier decay conjecture holds for $\mu$:
$$
 \int_{B_R}|\widehat\mu|^6\lesssim_\epsilon
 \begin{cases}R^{2-3s},&0<s\leq1/2,\\R^{1-s},&1/2\leq s\leq1.\end{cases}
$$
\begin{proof} Let $p=p(s)$, $\widehat{\mu_{\gamma_k}}= \widehat{\mu|_{\gamma_k}}$, and $\phi$ be a smooth approximation of $1_{B_R}$ with Fourier support in a ball of radius $R^{-1}$. Define, 
$$ f_\gamma=\phi\widehat{\mu_\gamma},\qquad
 f=\sum_\gamma f_\gamma=\phi\widehat\mu.$$
The function $f$ is Fourier supported in a reflection of $\mathbb{P}$. So we can apply Theorem \ref{maintheorem} to it. Summing over active arcs $\gamma_k$ and using H\"older's inequality, we get
\begin{align*}\sum_{\tau_k}\int W_{B_R}
\left(\sum_{\gamma_k\subset\tau_k}|f_{\gamma_k}|^2\right)^{p/2}&=\sum_{\tau_k}\int W_{B_R}\left(\sum_{\gamma_k\subset\tau_k}|f_{\gamma_k}|^2\mu(\gamma_k)^{2/p-1} \mu(\gamma_k)^{1-2/p}\right)^{p/2} \\ 
&\leq\sum_{\tau_k}\int W_{B_R}\left(\sum_{\gamma_k\subset\tau_k}|f_{\gamma_k}|^p\mu(\gamma_k)^{1-p/2}\right) \left(\sum_{\gamma_k\subset\tau_k}\mu(\gamma_k)\right)^{p/2-1} \\ 
&=\sum_{\tau_k}\mu(\tau_k)^{p/2-1}\sum_{\gamma_k\subset\tau_k}\mu(\gamma_k)^{1-p/2}\int W_{B_R}|f_{\gamma_k}|^p.\end{align*}
Since $f_{\gamma_k}=\phi\widehat{\mu_{\gamma_k}}$, we have $\|f_{\gamma_k}\|_\infty\lesssim\mu(\gamma_k)$. Therefore, by $L^2$-orthogonality, we have 
\begin{align*}
    \int W_{B_R}|f_{\gamma_k}|^p
& \leq\|f_{\gamma_k}\|_\infty^{p-2}\int W_{B_R}|f_{\gamma_k}|^2 \\ 
&\lesssim\mu(\gamma_k)^{p-2}  \sum_{\gamma\subset\gamma_k}  \int |f_\gamma|^2 
  \leq \mu(\gamma_k)^{p-2}\sum_{\gamma\subset\gamma_k}R^2\mu(\gamma)^2 
 \lesssim \mu(\gamma_k)^{p-2}R^{2-s}\sum_{\gamma\subset\gamma_k} \mu(\gamma) \\
 & \hspace{8.2 cm}= R^{2-s} \mu(\gamma_k)^{p-1}.
\end{align*}
Combining the above estimates with the condition, $|\gamma_k||\tau_k|=R^{-1}$, we get
\begin{align*}
 \sum_{\tau_k}\int W_{B_R} \left(\sum_{\gamma_k\subset\tau_k}|f_{\gamma_k}|^2\right)^{p/2}
 &\lesssim R^{2-s}\sum_{\tau_k}\mu(\tau_k)^{p/2-1}
 \sum_{\gamma_k\subset\tau_k}\mu(\gamma_k)^{p/2}\\
 &\leq R^{2-s}\sum_{\tau_k} \left(\mu(\tau_k)\max_{\gamma_k\subset\tau_k}\mu(\gamma_k)\right)^{p/2-1}\sum_{\gamma_k\subset\tau_k}\mu(\gamma_k)\\
 &\lesssim R^{2-s}R^{-s(p/2-1)}\sum_{\gamma_k}\mu(\gamma_k)=R^{2-sp/2}.
\end{align*}
Summing the $O(\log R)$ scales $\tau_k$ and using Theorem~\ref{maintheorem}, we get
\begin{equation}\label{psthnorm}
 \int_{B_R}|\widehat\mu|^{p(s)}\lesssim_\epsilon R^{2-sp(s)/2}.
\end{equation}
For $s\leq1/2$, $p(s)=6$. For $s\geq1/2$, $p(s)=2+2/s\leq6$ and $|\widehat\mu|\leq1$, so by interpolation we have that $$\int_{B_R}|\widehat\mu|^{6}\lesssim \int_{B_R}|\widehat\mu|^{p(s)}\lesssim_{\epsilon}R^{2-sp(s)/2}=R^{1-s}.$$ So we have the stated exponents.
\end{proof}
\end{corollary}
Note that by $L^2$-orthogonality we have $\int_{B_R}|\widehat\mu|^{2} \lesssim R^{2-s}$. Interpolating it with \eqref{psthnorm}, we get that for all $p \leq p(s)$, we have 
\begin{equation}\label{pthnorm}
  \int_{B_R}|\widehat\mu|^{p} \lesssim R^{2-sp/2}.  
\end{equation}
\begin{corollary}[Three-fold sumsets]\label{Sumset}
Let $K\subset\PP$ be compact with
$$
 s=\dim_{\mathrm H}K>0,\qquad\dim_{\mathrm A}K\leq\max\{1/2,s\}.
$$
Then
$$
 \dim_{\mathrm H}(K+K+K)\geq\min\{3s,1+s\}.
$$
\end{corollary}
\begin{proof}Fix $0<s'<s$. By Frostman's lemma there is an $s'$-Frostman probability measure $\mu$ on $K$. Set $\nu=\mu*\mu*\mu$. Then $\nu$ is a measure on $K+K+K$ and
$$
 |\widehat\nu(\xi)|^2=|\widehat\mu(\xi)|^6.
$$
Let $0<t<s'p(s)/2$ and choose $0<\epsilon<s'p(s)/2-t$. Since $s'p(s)/2<2$, the Fourier formula for the Riesz energy gives
\begin{align*}
 I_t(\nu)=\iint|x-y|^{-t}\,d\nu(x)\,d\nu(y)
\sim \int_{\mathbb R^2}|\widehat\mu(\xi)|^6|\xi|^{t-2}\,d\xi   \lesssim\int_{B_{1}}|\widehat\mu|^6 |\xi|^{t-2}+
\int_{B_{2^{j+1}}\setminus B_{2^{j}}}|\widehat\mu|^6 |\xi|^{t-2}.  
\end{align*}
Now using Corollary~\ref{FourierDecay}, we get
$$I_t(\nu) \lesssim 1+\sum_{j=0}^\infty 2^{j(t-2)}\int_{B_{2^{j+1}}}|\widehat\mu|^6 \lesssim \left(1+\sum_{j=0}^\infty 2^{j(t-s'p(s')/2+\epsilon)}\right)<\infty.$$   
Finite $t$-energy implies that the support of $\nu$ has Hausdorff dimension at least $t$. Letting $t\uparrow s'p(s)/2$ and then $s'\uparrow s$ gives
$$
 \dim_{\mathrm H}(K+K+K)\geq\frac{sp(s)}2
 =s+\frac{s}{\max\{1/2,s\}}=\min\{3s,1+s\}.
$$
\end{proof}
Both corollaries apply to $s$-Ahlfors-David regular sets. Thus the paper proves the Fourier decay conjecture for $s$-AD-regular measures and the bound $\dim_{\mathrm H}(K+K+K)\geq\min\{3s,1+s\}$ for $s$-AD-regular sets.

Theorem~\ref{maintheorem} and the two corollaries also hold for compact subsets of $C^3$ curves with nonzero curvature.
\section{Incidence theorem}
Let $1/2\leq\st\leq1$ and $p=2+2/\st$. For now on, we assume the following covering bound for the active directions. 
\begin{equation}\label{covering-bound}
 \#\{I_r\subset I_\rho:I_r\text{ is active}\}\lesssim C(\rho/r)^{\st},
 \qquad\delta\leq r\leq\rho\leq1.
\end{equation}
The implied constant is fixed. For an Assouad dimension bound, we use \eqref{assouad-counting} with exponent $\st+\eta$ and recover the endpoint at the end of Section~4. Thus we do not assume that the infimum defining Assouad dimension is attained. 

Let $\TT$ denote a collection of $\delta$-tubes in $[0,1]^2$, and let $Y$ denote a shading of this collection, i.e., for each $T\in\TT$, $Y(T)$ is a collection of $\delta$-squares incident to $T$. Let,
$$ Y(\TT)=\bigcup_{T\in\TT}Y(T). $$
\begin{definition}[Parameter of a tube] A $\delta$-tube, $T$ in $[0,1]^2$ is given by the $\delta$-neighborhood of a line $y=a_Tx+b_T$, contained in $[0,1]^2$. We identify the $\delta$-tube $T$ with parameters $(a_T, b_T)$. 
\end{definition}
\begin{definition} For $0<\beta<\alpha\ll1$, the shading is $(\alpha,\beta)$-two-ends if
$$
 \#(Y(T)\cap B(x,\delta^\alpha))\leq\delta^\beta\#Y(T),
 \qquad x\in\mathbb R^2,\ T\in\TT.
$$
A $\delta$-separated collection is a $(\delta,t,K)$-KT set if every ball of radius $r\geq\delta$ contains at most $K(r/\delta)^t$ of its elements. For tubes this condition is imposed in the parameter plane.
\end{definition}
We will use Theorem 2.3 of Demeter and O'Regan~\cite{DO25}, which we state here. It is based on the two-ends estimate of Wang and Wu~\cite{WW25}.
\begin{theorem}\label{twoends}
Let $\TT$ be a $(\delta,t,K_1)$-KT set, where $0<t<2$, and let $\sigma=\min\{t,2-t\}$. Suppose that every $Y(T)$ is a $(\delta,\sigma,K_2)$-KT set with cardinality comparable $\sim N$, and that the shading is $(\alpha,\beta)$-two-ends. Then, for every $\epsilon>0$,
$$
 N^{1/2}\delta^{t/2}\sum_{T\in\TT}\#(Y(T))
 \leq C(\epsilon,\alpha,\beta)K_1K_2^{1/2}
 \delta^{-O(\alpha)-\epsilon}\#(Y(\TT)).
$$
\end{theorem}
We now prove that under \eqref{covering-bound}, we can remove the two-ends hypothesis and get a similar conclusion as the above theorem.
\begin{theorem}\label{Incidencetheorem}
Let $K\geq1$, $1/2\leq\st\leq1$, and $p=2+2/\st$. Let $\TT$ be a collection of tubes with $\delta$-separated parameters such that the following hold.
\begin{enumerate}
\item For every parameter square $Q$ with $\delta\leq\ell(Q)\leq1$,
$$
 \#\{T\in\TT:(a_T,b_T)\in Q\}\leq K\ell(Q)/\delta.
$$
\item The directions satisfy \eqref{covering-bound}.
\end{enumerate}
Then, for an arbitrary shading, we have
\begin{equation}\label{incidence-shading}
 \sum_{T\in\TT}\#Y(T)\lesssim_\epsilon
 K^{1-2/p}(\delta^{-1}\#\TT)^{2/p}\bigl(\#Y(\TT)\bigr)^{1-2/p}.
\end{equation}
Consequently,
\begin{equation}\label{rrich}
 \int\left(\sum_{T\in\TT}1_T\right)^{p/2}
 \lesssim_\epsilon K^{p/2-1}\delta\#\TT.
\end{equation}
\end{theorem}
\begin{proof}We will first see that it is enough to prove the theorem with $K$ replaced by an absolute constant. To see this, let us divide the tube set $\TT$ into $\lceil K\rceil$ parts $\TT_i$ such that
$$
 \#\{T\in\TT_i:(a_T,b_T)\in Q\}\lesssim\ell(Q)/\delta.
$$
If the theorem holds for all $\TT_i$, then
$$
 \sum_{T\in\TT_i}\#Y(T)\lesssim_\epsilon
 (\delta^{-1}\#\TT_i)^{2/p}\bigl(\#Y(\TT_i)\bigr)^{1-2/p}.
$$
Summing over all $i$ and using H\"older's inequality, we get
\begin{align*}
 \sum_T\#Y(T)&\lesssim_\epsilon
\delta^{-2/p}\sum_i(\#\TT_i)^{2/p}\bigl(\#Y(\TT_i)\bigr)^{1-2/p}\\
 &\leq C_\epsilon\delta^{-\epsilon}
(\delta^{-1}\#\TT)^{2/p}\left(\sum_i\#Y(\TT_i)\right)^{1-2/p}\\
 &\lesssim_\epsilon K^{1-2/p}(\delta^{-1}\#\TT)^{2/p}\bigl(\#Y(\TT)\bigr)^{1-2/p}.
\end{align*}
So now we can assume that $K \sim 1$.

Let $D(\delta)$ be the smallest constant such that
$$
 \sum_{T\in\TT}\#Y(T)\leq D(\delta)
 (\delta^{-1}\#\TT)^{2/p}\bigl(\#Y(\TT)\bigr)^{1-2/p}
$$
holds for all $\delta$-tube sets satisfying the two conditions, and all shadings. We want to prove that for any $\epsilon>0$, there exists $C_\epsilon$ such that $D(\delta)\leq C_\epsilon\delta^{-\epsilon}$.

We prove the result by induction. Our base case is $\delta>1/10$. There are only boundedly many separated tube parameters and $\delta$-squares at these scales, so $D(\delta)\lesssim1$. 

Let $0<\beta<\alpha\ll1$ and $\eta>0$ be chosen later.
Let us assume that our result holds at all scales larger than $\delta^{1-\alpha}$. We will prove that it also holds at scale $\delta$. After a $\sim|\log\delta|$ loss, we can assume that $\#Y(T)\sim N$ for all tubes. There are two cases: either the shading is $(\alpha,\beta)$-two-ends for at least half of the tubes, or it is not.

\medskip\noindent\textbf{Case 1.} The shading $Y(T)$ is $(\alpha,\beta)$-two-ends for at least half of the tubes. We keep those tubes. Since $\#Y(T)\sim N$, this changes the total number of incidences by at most an absolute factor. Here we use Theorem~\ref{twoends} with $t=1$. Thus $\sigma=1$, and the requirement for $Y(T)$ to be a $(\delta,\sigma,K_2)$-KT set is satisfied with $K_2=1$. Since $\st\geq1/2$ and $N\lesssim\delta^{-1}$, we have
$$
 (N\delta)^{\st}\sum_T\#Y(T)
 \lesssim (N\delta)^{1/2}\sum_T\#Y(T)
 \leq C(\eta,\alpha,\beta)\delta^{-C\alpha-\eta}\#Y(\TT).
$$
Since $\sum_T\#Y(T)\sim N\#\TT$, we have
$$
 \left(\frac{\sum_T\#Y(T)}{\#\TT}\right)^{\st}
 \delta^{\st}\sum_T\#Y(T)
 \leq C(\eta,\alpha,\beta)\delta^{-C\alpha-\eta}\#Y(\TT).
$$
Therefore,
$$
 \sum_T\#Y(T)\leq C(\eta,\alpha,\beta)\delta^{-C\alpha-\eta}
 (\delta^{-1}\#\TT)^{\st/(1+\st)}\bigl(\#Y(\TT)\bigr)^{1/(1+\st)}.
$$
Observing that $p/2=1+1/\st$, we get the required estimate in Case 1.

\medskip\noindent\textbf{Case 2.} The $(\alpha,\beta)$-two-ends condition does not hold for at least half of the tubes in $\TT$. For these tubes,
$$
 \#\bigl(Y(T)\cap B(x,\delta^\alpha)\bigr)>\delta^\beta\#Y(T),
 \quad\text{for some }x.
$$
Divide $[0,1]^2$ into squares of side length $\delta^\alpha$. For each tube, choose only one such square $Q$ containing at least $ \sim \delta^\beta N$ shaded squares. 

We dilate each square $Q$ by $\delta^{-\alpha}$. Thus $Q$ dilates to a unit square, and a $\delta\times\delta^\alpha$ tube segment dilates to a tube of size $\delta^{1-\alpha}\times1$. Let $\TT_Q$ denote the resulting set of dilated tubes. If two tubes have transverse displacement $\lesssim\delta$ and make an angle $\lesssim\delta^{1-\alpha}$ with each other, then they represent the same dilated tube. After a $\sim |\log\delta|$ loss, we can assume that each dilated tube represents $M$ to $2M$ original $\delta$-tubes. We want to estimate
$$
 \#\{T_Q\in\TT_Q:(a_{T_Q},b_{T_Q})\in q\}.
$$
Before dilation, the parameter square $q$ is a parallelogram with side lengths comparable to $\ell(q)$ and $\ell(q)\delta^\alpha$. This is because the angles do not change upon dilation, and the intercepts do. In an $\ell(q)$-arc, by \eqref{covering-bound}, the number of active $\ell(q)\delta^\alpha$-arcs is at most
$$
 \left(\frac{\ell(q)}{\ell(q)\delta^\alpha}\right)^{\st}
 =\delta^{-\alpha\st}.
$$
Each parameter square of side length $\ell(q)\delta^\alpha$ contains at most $\ell(q)\delta^\alpha/\delta$ original tubes. Dividing by $M$, we obtain
$$
 \#\{T_Q\in\TT_Q:(a_{T_Q},b_{T_Q})\in q\}
 \lesssim\frac{\delta^{-\alpha\st}\ell(q)}{M\delta^{1-\alpha}}.
$$
Thus $\TT_Q$ is a $(\delta^{1-\alpha},1,C\delta^{-\alpha\st}/M)$-KT set. The directions still satisfy \eqref{covering-bound}, since they are a subset of the original directions. For each dilated tube $T_Q\in\TT_Q$, retain the shading of one represented $\delta$-tube inside $Q$. Let that shading be $Y'(T_Q)$. This shading has at least $ \sim\delta^\beta N$ squares and lies in a fixed enlargement of $T_Q$. By the definition of $D(\delta^{1-\alpha})$, we have
$$
 \sum_{T_Q\in\TT_Q}\#Y'(T_Q)
 \lesssim D(\delta^{1-\alpha})
 \left(\frac{\delta^{-\alpha\st}}M\right)^{1-2/p}
 (\delta^{\alpha-1}\#\TT_Q)^{2/p}
 \bigl(\#Y'(\TT_Q)\bigr)^{1-2/p}.
$$
Now observe that
$$
 \sum_{T\in\TT}\#Y(T)
 \lesssim\delta^{-\beta}M\sum_Q\sum_{T_Q\in\TT_Q}\#Y'(T_Q),
$$
and
$$
 \sum_Q\#\TT_Q\lesssim\frac{\#\TT}M,
 \qquad \sum_Q\#Y'(\TT_Q)\lesssim\#Y(\TT).
$$
Here each original tube was used in one square only, and the squares $Q$ are disjoint. Putting these equations together and applying H\"older's inequality gives
\begin{align*}
 \sum_{T\in\TT}\#Y(T) & \lesssim \delta^{-\beta}D(\delta^{1-\alpha})
 M\left(\frac{\delta^{-\alpha\st}}M\right)^{1-2/p}
 \delta^{(\alpha-1)2/p} \sum_Q (\#\TT_Q)^{2/p}
 \bigl(\#Y'(\TT_Q)\bigr)^{1-2/p}\\
 &\lesssim \delta^{-\beta}D(\delta^{1-\alpha})
 M\left(\frac{\delta^{-\alpha\st}}M\right)^{1-2/p}
 \delta^{(\alpha-1)2/p}
 \left(\frac{\#\TT}M\right)^{2/p}
 \bigl(\#Y(\TT)\bigr)^{1-2/p}\\
 &=\delta^{-\beta}D(\delta^{1-\alpha})
 (\delta^{-1}\#\TT)^{2/p}\bigl(\#Y(\TT)\bigr)^{1-2/p}.
\end{align*}
Combining Cases 1 and 2, and including the logarithmic losses, we get
$$
 D(\delta)\leq (|\log\delta|)^C
 \left[C(\eta,\alpha,\beta)\delta^{-C\alpha-\eta}
       +\delta^{-\beta}D(\delta^{1-\alpha})\right].
$$
Now we choose $\alpha$, $\beta$, and $\eta$ such that
$$
 \alpha=\min\left\{\frac1{100},\frac{\epsilon}{100(C+1)}\right\},
 \qquad \eta=\frac{\epsilon}{100},
 \qquad \beta=\frac{\alpha\epsilon}{100},
$$
Thus $C\alpha+\eta\leq\epsilon/50$. By the induction hypothesis, we have
$$ \delta^{-\beta}D(\delta^{1-\alpha})
 \leq C_\epsilon\delta^{-\epsilon}\delta^{\alpha\epsilon-\beta}.$$
By our choice of $\beta$, we have $\alpha\epsilon-\beta>0$. For sufficiently small $\delta$, all the fixed constants and logarithms in the $D(\delta)$ term are absorbed by this positive power.  Hence $D(\delta)\leq C_\epsilon\delta^{-\epsilon}$. This proves \eqref{incidence-shading}.

Let $1\leq r\leq\#\TT$ be dyadic, and let $P_r$ be the set of $\delta$-squares incident to $\sim r$ tubes. Let the shading $Y(T)$ consist of the squares in $P_r$ incident to $T$. Then we have
$$
 r\#P_r\lesssim_\epsilon K^{1-2/p}(\delta^{-1}\#\TT)^{2/p}(\#P_r)^{1-2/p},
$$
Rearranging the terms, we get
$$
 r^{p/2}\#P_r\lesssim_\epsilon K^{p/2-1}\delta^{-1}\#\TT.
$$
We have
$$
 \int\left(\sum_{T\in\TT}1_T\right)^{p/2}
 \lesssim\sum_r r^{p/2}\#P_r\,\delta^2
 \lesssim_\epsilon K^{p/2-1}\delta\#\TT.
$$
Since there are $O(\sim |\log\delta|)$ values of $r$, this proves \eqref{rrich}.
\end{proof}

\section{The Main Result}
We first prove the square function estimate under \eqref{covering-bound}.
\subsection{Square function estimates}
\begin{proposition}\label{squarefunction}
Let $0<s\leq1$. Assume $f: \mathbb{R}^2 \rightarrow \mathbb{C}$ is a Schwarz function such that $\supp\widehat f\subset N_{R^{-1}}(\PP)$ and that the active arcs satisfy the
covering bound \eqref{covering-bound}. Let $\gamma_k$ and $\tau_k$ have lengths $2^{-k}R^{-1/2}$ and $2^kR^{-1/2}$,
respectively. Then, for $2\leq p\leq2+2/\st$,
$$
 \int_{B_R}\Big(\sum_{\gamma_k}|f_{\gamma_k}|^2\Big)^{p/2}\lesssim_\epsilon
 \sum_{j\geq k}\sum_{\tau_j}\int W_{B_R}\Big(\sum_{\gamma_j\subset\tau_j}|f_{\gamma_j}|^2\Big)^{p/2}.
$$
Here the sums stop when $2^jR^{-1/2}=1$. 
\end{proposition}
\begin{proof} Let $\delta=2^kR^{-1/2}$. For each direction $\tau_k$, use a tiling of $B_R$ by $R\delta\times R$ tubes. For $x\in T$, local constancy gives
$$
 \sum_{\gamma_k\subset\tau_k}|f_{\gamma_k}(x)|^2
 \lesssim\frac1{|T|}\int\sum_{\gamma_k\subset\tau_k}|f_{\gamma_k}|^2\omega_T.
$$
For dyadic $\lambda>0$, let
$$
 \TT_\lambda=\Big\{T:\lambda^2\leq\frac1{|T|}\int\sum_{\gamma_k\subset\tau_k}|f_{\gamma_k}|^2\omega_T<4\lambda^2\Big\}.
$$
Consequently,
$$\sum_{\gamma_k}|f_{\gamma_k}|^2\lesssim\sum_\lambda\lambda^2\sum_{T\in\TT_\lambda}1_T
 \qquad\text{on }B_R.$$
Fix $x\in B_R$. There are at most $N \lesssim R^C$ tubes in these tilings contain $x$. If all their amplitudes are zero, then there is nothing to prove. So let $\lambda_{\max}$ be their largest dyadic amplitude. The contribution from $\lambda<\lambda_{\max}/\sqrt N$ is at most $\lambda_{\max}^2$. The
remaining range contains $O(\log R)$ dyadic values. Therefore, H\"older gives
$$\Big(\sum_\lambda\lambda^2\sum_{T\in\TT_\lambda}1_T(x)\Big)^{p/2}
 \lesssim (\log R)^{p/2-1}\sum_\lambda\lambda^p\Big(\sum_{T\in\TT_\lambda}1_T(x)\Big)^{p/2}.
$$
After integrating, we get
\begin{equation}\label{SumoverLambda}
\int_{B_R}\Big(\sum_{\gamma_k}|f_{\gamma_k}|^2\Big)^{p/2}\lesssim_\epsilon
\sum_\lambda\lambda^p\int_{B_R}\Big(\sum_{T\in\TT_\lambda}1_T\Big)^{p/2}.
\end{equation}
Dilating by $R^{-1}$ takes the tubes to $\delta$-tubes in a bounded square, that is $[0,1]^2$, up to fixed geometric constants. Hence
\begin{equation}\label{dilation}
 \int_{B_R}\Big(\sum_{T\in\TT_\lambda}1_T\Big)^{p/2}
 \lesssim R^2\int_{[0,1]^2}\Big(\sum_{T\in\TT_\lambda}1_T\Big)^{p/2}.
\end{equation}
For each dyadic square $Q$, let
$$N_\lambda(Q)=\#\{T\in\TT_\lambda:(a_T,b_T)\in Q\},\qquad
 K(T)=\max_{\substack{(a_T,b_T)\in Q\\ \delta\leq\ell(Q)\leq1}}
       \frac{\delta N_\lambda(Q)}{\ell(Q)}.$$
Choose one maximizing square $Q_T$, for which the value $K(T)$ is obtained. We separate the tubes according to the value $K(T)$. Since $1\lesssim K(T)\lesssim\delta^{-1}$, we have $O(|\log\delta|)$ such dyadic values. Let
$$
 \TT_{\lambda,K}=\{T\in\TT_\lambda:K\leq K(T)<2K,\, K \text{ dyadic}\}.
$$       
If $Q$ contains a tube $T_0\in\TT_{\lambda,K}$, then $\delta N_\lambda(Q)/\ell(Q)\leq K(T_0)<2K$. Thus the set $\TT_{\lambda,K}$ satisfies the  hypothesis of Theorem~\ref{Incidencetheorem} with constant $O(K)$. Since we also have the directional condition, H\"older followed by Theorem~\ref{Incidencetheorem} gives
\begin{align}\label{Maxsquare}
\int_{[0,1]^2}\Big(\sum_{T\in\TT_\lambda}1_T\Big)^{p/2}
 & \lesssim_\epsilon \sum_{K}\int_{[0,1]^2}\Big(\sum_{T\in \TT_{\lambda,K}}1_T\Big)^{p/2}\notag\\ 
 & \lesssim_\epsilon \sum_K K^{p/2-1}\delta\,\#\TT_{\lambda,K}\notag\\
 &\lesssim_\epsilon\sum_{T\in\TT_\lambda}\delta^{p/2}
       \Big(\frac{N_\lambda(Q_T)}{\ell(Q_T)}\Big)^{p/2-1}\notag\\
 &\lesssim_\epsilon\sum_Q\frac{\delta^{p/2}}{\ell(Q)^{p/2-1}}N_\lambda(Q)^{p/2}.
\end{align}
In the last line, we have used that there are at most $N_\lambda(Q)$ tubes with $Q_T=Q$. Combining
\eqref{SumoverLambda}, \eqref{dilation} and \eqref{Maxsquare}, and using $p/2\geq1$, gives
\begin{align}\label{SumoverQandLambda}
\int_{B_R}\Big(\sum_{\gamma_k}|f_{\gamma_k}|^2\Big)^{p/2}
 &\lesssim_\epsilon\sum_Q\frac{R^2\delta^{p/2}}{\ell(Q)^{p/2-1}}\sum_\lambda
 \big(\lambda^2N_\lambda(Q)\big)^{p/2}\notag\\
 &\lesssim_\epsilon \sum_Q\frac{R^2\delta^{p/2}}{\ell(Q)^{p/2-1}}
 \Big(\sum_\lambda\lambda^2N_\lambda(Q)\Big)^{p/2}.
\end{align}
For a fixed $Q$, the tubes with parameters in $Q$ lie in a fixed enlargement of a rectangle $T_Q$ of size $R\ell(Q)\times R$. Let
$\tau_j$ be its arc, such that $|\tau_j|=\ell(Q)$. Therefore
\begin{align}  \label{SmallertoBiggerTubes}
 \sum_\lambda\lambda^2N_\lambda(Q)&\lesssim
 \sum_{(a_T,b_T)\in Q}\frac1{|T|}\int\sum_{\gamma_k\subset\tau_k}|f_{\gamma_k}|^2\omega_T\notag\\
&\lesssim\frac1{R^2\delta}\int\sum_{\gamma_k\subset\tau_j}|f_{\gamma_k}|^2\omega_{T_Q}.
\end{align}
The weight $\omega_{T_Q}$ is Fourier supported on its dual rectangle, i.e. on arcs of length $(R\ell(Q))^{-1}$. Hence by $L^2$ orthogonality we have
\begin{equation}\label{Orthogonal}
\int\sum_{\gamma_k\subset\tau_j}|f_{\gamma_k}|^2\omega_{T_Q}
\lesssim\int\sum_{\gamma_j\subset\tau_j}|f_{\gamma_j}|^2\omega_{T_Q}.
\end{equation}
Substituting \eqref{SmallertoBiggerTubes} and \eqref{Orthogonal} into \eqref{SumoverQandLambda}, and then applying H\"older, gives
\begin{align*}
\int_{B_R}\Big(\sum_{\gamma_k}|f_{\gamma_k}|^2\Big)^{p/2}
 &\lesssim_\epsilon\sum_Q |T_Q|^{1-p/2}
 \Big(\int\sum_{\gamma_j\subset\tau_j}|f_{\gamma_j}|^2\omega_{T_Q}\Big)^{p/2}\\
&\lesssim_\epsilon\sum_Q\int\Big(\sum_{\gamma_j\subset\tau_j}|f_{\gamma_j}|^2\Big)^{p/2}\omega_{T_Q}.
\end{align*}
For fixed $j$ and $\tau_j$, the corresponding rectangles have bounded overlap and  $\sum \omega_{T_Q} \lesssim W_{B_R}$. This proves the proposition.

We note that the same estimate also works for tube estimates. Let $k=0$, so $|\gamma_k|=R^{-1/2}$. We had used that $|f_{\theta}|^2 \lesssim \lambda^2\sim |T|^{-1}\int|f_{\theta}|^2\omega_T$. So instead of working with $|f_{\theta}|$, we can work with these averages and apply \eqref{SumoverLambda}-\eqref{Orthogonal} to get,
\begin{equation} \label{TubeEstimates}
    \int W_{B_R}(x)\Big(\sum_\theta\sum_{T\in\TT(\theta)}
 \Big[\frac1{|T|}\int|f_\theta|^2\omega_T\Big]1_T(x)\Big)^{p/2}\,dx\lesssim_\epsilon \sum_{j\geq k}\sum_{\tau_j}\int W_{B_R}\Big(\sum_{\gamma_j\subset\tau_j}|f_{\gamma_j}|^2\Big)^{p/2}.
\end{equation}

\end{proof}
We now prove a near-fullness lemma, which will be used later in the proof of our main theorem.
\begin{lemma}\label{NearfullnessLemma}
Assume $f: \mathbb{R}^2 \rightarrow \mathbb{C}$ is a Schwarz function such that $\supp\widehat f\subset N_{S^{-1}}(\PP)$. Let $c,d>0$ and let $\gamma$ denote an $S^{-1}$-arc. Assume there exists a dyadic scale $\rho\geq S^{-1+c}$ such that
\begin{equation}
 \#\{\gamma\subset I_\rho:f_\gamma\ne0\}\geq(S\rho)^d
 \quad\text{for an active }\rho\text{-arc }I_\rho.
 \label{big arc}
\end{equation}
Then for every $\eta>0$ there exists $c_\eta>0$, independent of $S$, such that the following hold for some $d_0\geq d$.
\begin{enumerate}
 \item[(i)] There exists a dyadic scale $\rho_0>S^{-1+c_\eta c}$ such that
 $$
 \#\{\gamma\subset I_{\rho_0}:f_\gamma\ne0\}\geq(S\rho_0)^{d_0}
 \quad\text{for an active }\rho_0\text{-arc }I_{\rho_0}.
 $$
 \item[(ii)] For every dyadic arc $I_r$ with $S^{-1}\leq r\leq\rho_0$,
 $$
 \#\{\gamma\subset I_r:f_\gamma\ne0\}\leq(S\rho_0)^\eta(Sr)^{d_0}.
 $$
\end{enumerate}
\end{lemma}
\begin{proof}
Let $A_f=\{\gamma:f_\gamma\ne0\}$. We may assume $0<\eta<1/4$. Let
$$
 d_1=\max_{\substack{I_r\text{ active and dyadic}\\r\geq S^{-1+c}}}
      \frac{\log\#(A_f\cap I_r)}{\log(Sr)} .
$$
From the assumption \eqref{big arc} of the lemma, we see that $d_1\geq d$. This does not yet give (ii) at the smaller scales. Start with a scale $\rho_1\geq S^{-1+c}$ such that
$$
 d_1=\frac{\log\#(A_f\cap I_{\rho_1})}{\log(S\rho_1)}.
$$
If, for every scale $S^{-1}\leq r<\rho_1$ and every $r$-arc, we have
$$
 \#(A_f\cap I_r)\leq(S\rho_1)^\eta(Sr)^{d_1}
$$
then take $\rho_0=\rho_1$ and $d_0=d_1$. If not, choose a scale $r_1<\rho_1$ and an arc $I_{r_1}$ such that
$$
 \#(A_f\cap I_{r_1})>(S\rho_1)^\eta(Sr_1)^{d_1}.
$$
Trivially, $\#(A_f\cap I_{r_1})\leq Sr_1$. Let $s_{r_1},s_{\rho_1}$ be such that $r_1=S^{-1+s_{r_1}}$ and $\rho_1=S^{-1+s_{\rho_1}}$. Combining these two inequalities, we get
$$
 \eta s_{\rho_1}<(1-d_1)s_{r_1}\leq s_{r_1}.
$$
Now let us maximize our exponent using the scale $S^{-1+\eta s_{\rho_1}}$ instead of $S^{-1+c}$. Let
$$
 d_2=\max_{\substack{I_r\text{ active and dyadic}\\r\geq S^{-1+\eta s_{\rho_1}}}}
 \frac{\log\#(A_f\cap I_r)}{\log(Sr)}.
$$
By maximality,
$$
 d_2\geq\frac{\log\#(A_f\cap I_{r_1})}{\log(Sr_1)}
 >d_1+\eta\frac{s_{\rho_1}}{s_{r_1}}.
$$
Since $r_1<\rho_1$, we have $s_{r_1}<s_{\rho_1}$. Therefore $d_2>d_1+\eta$.

Let $\rho_2=S^{-1+s_{\rho_2}}$ be a scale such that an active arc $I_{\rho_2}$ achieves the maximum exponent $d_2$. Repeat the same process. If, for every $S^{-1}\leq r<\rho_2$ and every $r$-arc, we have
$$
 \#(A_f\cap I_r)\leq(S\rho_2)^\eta(Sr)^{d_2},
$$
then take $\rho_0=\rho_2$ and $d_0=d_2$. If not, there is an $r_2=S^{-1+s_{r_2}}<\rho_2$ and an arc for which this inequality fails. The same argument gives $\eta s_{\rho_2}<s_{r_2}<s_{\rho_2}$, and the next maximum exponent $d_3$ satisfies
$$
 d_3>d_2+\eta>d+2\eta.
$$
There can only be $\lceil1/\eta\rceil+1$ stages, since every exponent is at most 1. At each stage $s_{\rho_{i+1}}\geq\eta s_{\rho_i}$. Thus there exists a scale $\rho_0=S^{-1+s_{\rho_0}}$ such that
$$
 s_{\rho_0}\geq\eta^{\lceil1/\eta\rceil+1}c.
$$
Taking $c_\eta=\tfrac12\eta^{\lceil1/\eta\rceil+1}$ gives $\rho_0>S^{-1+c_\eta c}$, and (i) and (ii) are satisfied.
\end{proof}
We now estimate the square functions in the near-full case.
\begin{lemma}\label{Nearfullcase}
Assume $f: \mathbb{R}^2 \rightarrow \mathbb{C}$ is a Schwarz function such that $\supp\widehat f\subset N_{S^{-1}}(\PP)$ and that . Let $\eta>0$, and $0<d\leq1$. The $S^{-1}$-arcs are denoted by $\gamma$. Suppose $\|f_\gamma\|_\infty\lesssim\lambda$ and
$$
 \#\{\gamma\subset I_r:f_\gamma\ne0\}\lesssim S^\eta(Sr)^d,
 \qquad S^{-1}\leq r\leq1.
$$
Let $|\gamma_k|=2^{-k}S^{-1/2}$ and $|\tau_k|=2^kS^{-1/2}$, where $1\leq 2^{k}\leq S^{1/2}$. For $2\leq p\leq6$, we have
$$
 \sum_{\tau_k}\int W_{B_S}\left(\sum_{\gamma_k\subset\tau_k}|f_{\gamma_k}|^2\right)^{p/2}
 \lesssim\lambda^p\#\{\gamma:f_\gamma\ne0\}S^{2+\eta(p-2)+d(p/2-1)}.
$$
\end{lemma}
\begin{proof} For a fixed $\gamma_k$, let $n_{\gamma_k}$ be the number of
active $S$-arcs contained in it. Then $\|f_{\gamma_k}\|_\infty\lesssim\lambda n_{\gamma_k}$. Therefore, by $L^2$-orthogonality
\begin{align*}
     \int W_{B_S}|f_{\gamma_k}|^p \lesssim \|f_{\gamma_k}\|_\infty^{p-2} \int W_{B_S}|f_{\gamma_k}|^2 \lesssim \lambda^p n_{\gamma_k}^{p-1}S^2.
\end{align*}
For a fixed $\tau_k$, let $n_{\tau_k}=\sum_{\gamma_k\subset\tau_k}n_{\gamma_k}$. Hence H\"older gives
$$
\Big(\sum_{\gamma_k\subset\tau_k}|f_{\gamma_k}|^2\Big)^{p/2}
 \leq n_{\tau_k}^{p/2-1}\sum_{\substack{\gamma_k\subset\tau_k\\n_{\gamma_k}>0}} |f_{\gamma_k}|^p n_{\gamma_k}^{1-p/2}.
$$
After integration, we get
\begin{align*}
 \sum_{\tau_k}\int W_{B_S}\left(\sum_{\gamma_k\subset\tau_k}|f_{\gamma_k}|^2\right)^{p/2} &  \lesssim_{\epsilon} \lambda^p S^2 \sum_{\tau_k} n_{\tau_k}^{p/2-1} \sum_{\gamma_k\subset\tau_k}n_{\gamma_k}^{p/2} \\
& \leq \lambda^p S^2 \sum_{\tau_k} n_{\tau_k}^{p/2-1} (\max n_{\gamma_k})^{p/2-1} \sum_{\gamma_k\subset\tau_k}n_{\gamma_k} \\
& = \lambda^p S^2 \sum_{\tau_k} n_{\tau_k}^{p/2} (\max n_{\gamma_k})^{p/2-1} . \\
&\lesssim \lambda^p S^2\#\{\gamma:f_\gamma\ne0\}
      [\max n_{\tau_k}\max n_{\gamma_k}]^{p/2-1}\\
 &\lesssim \lambda^p\#\{\gamma:f_\gamma\ne0\}S^{2+\eta(p-2)+d(p/2-1)} .
\end{align*}
In the last line we used the assumed bound for the number of active $S^{-1}$-arcs and $|\gamma_k||\tau_k|=S^{-1}$. This proves the lemma.
\end{proof}
We will now prove Theorem~\ref{maintheorem}.
\begin{proof}[Proof of Theorem~\ref{maintheorem}]
Recall the notation \eqref{Notation1} and \eqref{Notation2} from Section~2.Proposition~\ref{squarefunction} gives
\begin{equation}
 \EE_f(t,B_R)\lesssim_\epsilon\sum_{\substack{L\ {\rm dyadic}\\(Rt)^{-1}\leq L\leq1}} S_f(R,L,B_R),
 \qquad R^{-1}\leq t\leq R^{-1/2}.
 \label{Baset}
\end{equation}
Let $\sigma$ be the infimum of the exponents $a\geq0$ for which $\EE_f(t,B_R)\lesssim_\epsilon (Rt)^a
M_f(R,B_R)$ holds for every $\epsilon>0$, uniformly in $f$, $R>1$ and $R^{-1}\leq t\leq1$. The set
is nonempty since Cauchy-Schwarz within a $t$-arc gives
$$
\EE_f(t,B_R)\lesssim(Rt)^{p/2}\EE_f(R^{-1},B_R)\lesssim(Rt)^{p/2}M_f(R,B_R).
$$
Thus $p/2$ is one such exponent. For a given
$\epsilon>0$, use the exponent $\sigma+\epsilon/2$ and take the error exponent to be
$\epsilon/2$. Since $Rt\leq R$, we have $R^{\epsilon/2}(Rt)^{\sigma+\epsilon/2}\leq R^\epsilon(Rt)^\sigma$.
Hence
\begin{equation}\label{sigma}
 \EE_f(t,B_R)\lesssim_\epsilon (Rt)^\sigma M_f(R,B_R).
\end{equation}
We want to prove that $\sigma=0$. Suppose, for contradiction, that $\sigma>0$. Let $K$ be large and
$\beta,\bt,\eta>0$ be small, to be chosen later, with $\beta<\sigma/4$. Define
\begin{equation} \label{Gainfunction}
 e(d)=\beta\exp\Big(-\frac{Kd}{\bt}\Big).
\end{equation}
We will prove by induction on $d$ that
\begin{equation}\label{GaininExponent}
 \EE_f(t,B_R)\lesssim_\epsilon (Rt)^{\sigma-e(d)}M_f(R,B_R)
\end{equation}
whenever
\begin{equation}\label{FrostmanExponent}
 N_f(I_r):=\#\{\gamma\subset I_r:|\gamma|=R^{-1},\, f_\gamma\ne0\}\lesssim(Rr)^d,
 \qquad R^{-1}\leq r\leq1.
\end{equation}
The induction is finite through intervals of width $\bt$. This will prove that $\sigma=0$. 

\medskip\noindent\textbf{Base case.}Our base case follows from Cauchy-Schwarz. By \eqref{FrostmanExponent}, there are at most $\sim R^d$ active $R^{-1}$-caps. Since $p\leq6$, we have $dp/2\leq3d$. Thus, if $d\leq(\sigma-\beta)/6$, then
\begin{equation}\label{CS}
 \frac{dp}{2}\leq3d\leq\frac{\sigma-\beta}2\leq\frac{\sigma-e(d)}2.
\end{equation}
To obtain \eqref{GaininExponent} for $\EE_f(t,B_R)$, first suppose $R^{-1}\leq t\leq R^{-1/2}$. Then Proposition~\ref{squarefunction} gives
$$
 \EE_f(t,B_R)\lesssim_\epsilon M_f(R,B_R)
 \leq(Rt)^{\sigma-e(d)}M_f(R,B_R).
$$
If $t>R^{-1/2}$, apply Cauchy-Schwarz within each $t$-arc to obtain
$$
 \sum_{I\in\Part_t}|f_I|^2
 \leq\#\{\gamma:f_\gamma\ne0\}\sum_\gamma|f_\gamma|^2.
$$
Consequently, using \eqref{CS} and $Rt>R^{1/2}$, we get
\begin{align*}
 \EE_f(t,B_R)
 &\lesssim R^{dp/2}\EE_f(R^{-1},B_R)\\
 &\lesssim R^{(\sigma-e(d))/2}M_f(R,B_R)
 \leq(Rt)^{\sigma-e(d)}M_f(R,B_R).
\end{align*}
This proves \eqref{GaininExponent} for sufficiently small dimension $d$.

Now suppose \eqref{GaininExponent} has been proved for every $d'\leq d-\bt$. We will now prove \eqref{GaininExponent} for $d$. Only
$t>R^{-1/2}$ needs to be considered. Choose $\kappa=2^{-N}$, depending on $d$, and put $r_*=R^{-1/2+\kappa}$. Take the squares $Q$ of side $R^{1/2}$ from the tiling of the plane and consider those that meet $B_R$.

We begin with the very standard canonical wave-packet decomposition. For every canonical arc $\theta$, choose a nonnegative smooth partition of unity $\{\psi_{\theta,T}\}_T$ such that
$$
 f_{\theta,T}=\psi_{\theta,T} f_\theta,\qquad 0\leq\psi_{\theta,T}\leq1,\qquad
 \sum_T\psi_{\theta,T}=1,\qquad f_\theta=\sum_T f_{\theta,T}.
$$
The function $\psi_{\theta,T}$ decays rapidly away from the $R^{1/2} \times R$ tube $T$ and its Fourier support is in a fixed dilation of the dual rectangle. Consequently, the Fourier support of $f_{\theta,T}$ is in a fixed enlargement of $\theta$.

We assume $M_f(R,B_R)>0$ (otherwise there is nothing to prove). Choose $0<\omega<1/4$ to be small and consider the tubes $T$ for which $R^{\omega}T$ meets $B_R$. There are at most $\sim R^2$ such tubes. By the rapid decay of $\psi_{\theta,T}$, for each
$\theta$ and $x\in B_R$,
$$
 \left|\sum_{\substack{T\in\TT(\theta)\\
 R^{\omega} T\cap B_R=\varnothing}}f_{\theta,T}(x)\right|
 \lesssim_B R^{-A}|f_\theta(x)|,
$$
where $A$ can be taken arbitrarily large. Cauchy-Schwarz over the canonical arcs, followed by Proposition~\ref{squarefunction} then give that the discarded packets contribute at most
$ \lesssim R^{-A+10}M_f(R,B_R)$. Local constancy and the decay of $\psi_{\theta,T}$ give
$$
 \|f_{\theta,T}\|_\infty^2\lesssim |T|^{-1}\int |f_\theta|^2\omega_T.
$$
For a retained tube, $\omega_T\lesssim
R^{C\omega}W_{B_R}$. Using H\"older gives
$$
 \left(\frac1{|T|}\int |f_\theta|^2\omega_T\right)^{p/2}
 \lesssim |T|^{-1}\int |f_\theta|^p\omega_T
 \lesssim R^{-3/2+C\omega}M_f(R,B_R).
$$
Taking $\omega$ small, the square roots of these tube averages are at most $R M_f(R,B_R)^{1/p}$ for sufficiently large $R$.

For dyadic $\lambda>0$, define, using the retained tubes,
\begin{equation} \label{amplitude}
 \begin{aligned}
 \TT_{\theta,\lambda}&=\left\{T:\lambda^2\leq\frac1{|T|}\int|f_\theta|^2\omega_T<4\lambda^2\right\},\\
 f_\theta^\lambda&=\sum_{T\in\TT_{\theta,\lambda}}f_{\theta,T},
 \qquad f^\lambda=\sum_\theta f_\theta^\lambda.
 \end{aligned}
\end{equation}
For every selected packet, local constancy and the definition give
$$
 \|f_{\theta,T}\|_\infty\lesssim\lambda,
 \qquad \lambda^2|T|\leq\int|f_\theta|^2\omega_T.
$$
The contribution of amplitudes $\lambda<R^{-10}M_f(R,B_R)^{1/p}$ is therefore at most $\lesssim$
$$ R^2(R^2 R^{-10}M_f(R,B_R)^{1/p})^p\lesssim R^{-10+p}M_f(R,B_R), $$ which is negligible.  We may therefore restrict $\lambda$ to  $R^{-10}M_f(R,B_R)^{1/p}\leq\lambda\leq R M_f(R,B_R)^{1/p}$. The ratio of the endpoints is $R^{11}$, so there are $O(\log R)$ such
dyadic classes, and we restrict our analysis to these classes. Using triangle inequality and H\"older gives
\begin{equation}\label{improved}
    \EE_f(t,B_R)\lesssim (\log R)^{p-1}\sum_\lambda \EE_{f^\lambda}(t,B_R)
              + C_\epsilon R^{-10+p}M_f(R,B_R).
\end{equation}
Therefore for the proof it suffices to establish, for each retained $\lambda$,
\begin{equation*}
 \EE_{f^\lambda}(t,B_R)\lesssim_\epsilon (Rt)^{\sigma-e(d)}M_f(R,B_R).
\end{equation*}
Here the function on the right is the original $f$. For each square $Q$, we will now estimate $\EE_{f^\lambda}(t,Q)$ depending on how ``sparse'' or ``dense'' the active wave packets that meet $Q$ are. A square $Q$ can have active dense and sparse branches at the same time. To fix this, we will show that we can simultaneously normalize the active wave packets for the squares $Q$, with very small loss.

For an interval $I$ of length $a$, let $\TT(I)$ be a usual tiling of the plane by half-open rectangles of size $R^{1/2}\times R^{1/2}a^{-1}$ oriented along the normal to the parabola at the centre of $I$. For each $(I,T)$ and dyadic $J \subset I$, choose one $T_J\in\TT(J)$ containing the centre of $T$. All the rectangles have width $R^{1/2}$. As the frequency arc gets smaller, the rectangle gets longer. Let $K\subset J$ be any smaller arc, and let $T_{K}$ be the tube chosen recursively as above. Then the angle between the tubes $T_{J}$ and $T_{K}$ is at most $O(|J|)$. Thus the difference between the centers of $T$ and $T_J$ in the transverse direction to $T_{K}$ is at most $\sim$
$$ R^{1/2}+ R^{1/2}|J|^{-1}|J| =O(R^{1/2}).$$
The difference along the direction of $T_{K}$ is at most $\sim$ $R^{1/2}|I|^{-1}.$ There are $O(\log R)$ many steps. Thus for any arc ${K}$ inside $I$, the difference between the centres of $T$ and $T_K$ is $O(\log R)R^{1/2}$ in the transverse direction and it is at most $\sim R^{1/2}(1/|I|+2/|I|+\cdots+ 1/|K|)\lesssim R^{1/2}|K|^{-1}$ along the tube. Therefore 
\begin{equation}\label{nestedTubes}
    T \subset O(\log R)T_{K}.
\end{equation} 
\begin{lemma}\label{SimultaneousNormalization}
For each canonical arc $\theta$ and $T\in\TT(\theta)$, let $g_{\theta,T}$ be a fixed wave packet in direction $\theta$, or zero. Assume $\|g_{\theta,T}\|_\infty\lesssim\lambda$ and that $R^{-1/2}$ is dyadic.
For a dyadic interval $I$ and $T\in\TT(I)$, define recursively
\begin{equation}\label{recursivelyg}
 g_{I,T}=\sum_{\substack{J\subset I,\ J\text{ dyadic}\\|J|=|I|/2,\ T\subset T_J}}g_{J,T_J},
 \qquad g_Q:=g_{[0,1],Q}.
\end{equation}
For each fixed $(I,T)$, the sum $g_{I,T}$ contains at most one wave packet for each canonical arc $\theta\subset I$. Then for every small $\wt>0$, there is a simultaneous decomposition of the
sums in \eqref{recursivelyg} into at most $M$ many groups such that $ M\le (C\log R)^{C/\wt} $ and, the following hold. 
\begin{enumerate}
 \item[(i)] For every $(I,T)$, the wave packets in $g_{I,T}$ are divided into disjoint groups.
 Every wave packet belongs to one group, i.e.,
 $$
 g_{I,T}=\sum_\alpha g_{I,T}^\alpha.
 $$
 In particular, $g_Q=\sum_\alpha g_Q^\alpha$.
 \item[(ii)] Let
 $$
 N_Q^\alpha(I):=\#\{\theta\subset I:(g_Q^\alpha)_\theta\ne0\}.
 $$
 For every dyadic $R^{-1/2}\leq r\leq1$ and $|I_r|=|J_r|=r$ such that $N_Q^\alpha(I_r), N_{Q'}^\alpha(J_r) \neq 0$, we have 
 \begin{equation}  \label{Normalizedsquares}
 (2R^{\wt})^{-1}N_{Q'}^\alpha(J_r)\leq N_Q^\alpha(I_r)\leq2R^{\wt} N_{Q'}^\alpha(J_r).
 \end{equation}
 \item[(iii)] For $p\geq2$ and dyadic $R^{-1/2}\leq t\leq1$,
 $$
 \EE_{g_Q}(t,Q)\leq M^{p-1}\sum_\alpha\EE_{g_Q^\alpha}(t,Q).
 $$
 \item[(iv)] For every nonnegative weight $W$,
 $$
 \sum_\alpha\int W\Big(\sum_\theta|(g_Q^\alpha)_\theta|^2\Big)^{p/2}
 \leq\int W\Big(\sum_\theta|(g_Q)_\theta|^2\Big)^{p/2}.
 $$
\end{enumerate}
\end{lemma}
\begin{proof} Choose a finite list of dyadic lengths
$$
 R^{-1/2}=a_0<a_1<\cdots<a_L=1,\qquad a_{i+1}/a_i\leq R^{\wt},
 \qquad L\lesssim1/\wt.
$$
We start at the canonical length $a_0=R^{-1/2}$. For each $\theta,T$ we either have the wave packet
$g_{\theta,T}$ with $\|g_{\theta,T}\|_\infty\lesssim\lambda$, or 0. Here $T$ is a tube of size $R^{1/2}\times R$.
There is no $\alpha$ yet. Now we move to the length $a_1$. Let $I$ be an arc of size $a_1$ and
$T\in\TT(I)$. Add the canonical wave packets just as in \eqref{recursivelyg}. Now we count the canonical
wave packets, let $N_1$ be their number and let $b_1$ be the integer such that
$2^{b_1}\leq N_1<2^{b_1+1}$. If $N_1=0$, there is no nonzero group at this pair.
For $N_1>0$, this sum belongs to the group $\alpha=(b_1)$, and we denote it by $g_{I,T}^{(b_1)}$.
Note that different $(I,T)$ might belong to different groups.

Now we move on to the next length $a_2$. Fix $(I,T)$, where $I$ has length $a_2$ and $T\in\TT(I)$.
We look at the smaller arcs of length $a_1$ and add sums belonging to the same group. Then count
the canonical wave packets in each sum, i.e., for each group $(b_1)$, look at the following sum:
$$
 \sum_{\substack{J\subset I,\ |J|=a_1\\T\subset T_J}}g_{J,T_J}^{(b_1)}.
$$
Let us say there are $N_2>0$ wave packets in this sum and $2^{b_2}\leq N_2<2^{b_2+1}$.
Then this sum belongs to the group $(b_1,b_2)$, and we denote it by $g_{I,T}^{(b_1,b_2)}$.
Several groups can occur at the same $(I,T)$, because we form a separate sum for each value of $b_1$.

Now we repeat the same process at every larger listed length $a_i$. At each $(I,T)$, where $I$ has
length $a_i$ and $T\in\TT(I)$, collect the functions corresponding to smaller arcs of length $a_{i-1}$
which belong to the same group given by an $(i-1)$-tuple. Add the functions which belong to the same
group, then count the canonical wave packets in each sum, and add a number to the $(i-1)$-tuple
depending on the dyadic interval that the count belongs to. If we are summing functions belonging to
group $\alpha'$ and the positive count lies in $[2^{b_i},2^{b_i+1})$, this sum belongs to the group
$(\alpha',b_i)$. It defines $g_{I,T}^{(\alpha',b_i)}$. Zero sums are omitted.

Finally we stop this process when we reach length 1. At this stage every group is identified by an
$L$-tuple, i.e., $\alpha=(b_1,b_2,\ldots,b_L)$. Finally we have
$$
 g_Q=\sum_\alpha g_Q^\alpha.
$$ Now let's fix $(I,T)$, where $a_i<|I|<a_{i+1}$ and $T \in \mathcal{T}(I)$. Divide $I$ into arcs of length $a_{i}$ and sum over the ones which belong to the same group. The resulting sum belongs to the same group given by an $i$-tuple $\alpha$. In this case we don't add anything to $\alpha$. This process gives us (i). The above equation is a particular case, when we have $(I,T)=([0,1], Q).$

At every step, each wave packet is in one smaller-arc group, and that group is included in one sum at the next length. The sum then receives one additional count label. Thus every wave packet occurs in exactly one group at each pair, which proves (i). The total number of wave packets in a sum is atmost $\sim R^{1/2}$, so each $b_i$ has at most $O(\log R)$ possibilities. Therefore the number of groups is at most
$$
 M\leq\big(C(1+\log R)\big)^L\leq\big(C(1+\log R)\big)^{C/\wt}.
$$

For $a_i\leq|I|<a_{i+1}$, by $\alpha|_I$ we mean the $i$-tuple given by the first
$i$ entries of $\alpha$. At the root interval, $\alpha|_{[0,1]}=\alpha$. At the canonical length it is empty and denotes the original packet.
For dyadic $J\subset I$, with $T_J$ obtained from $(I,T)$ by the fixed rectangle choices, we have
\begin{equation}\label{restrictiontoI}
\big(g_{I,T}^{\alpha|_I}\big)_J=0\qquad\text{or}\qquad g_{J,T_J}^{\alpha|_J}.
\end{equation}
Indeed, at the next smaller dyadic length the sum defining $g_{I,T}^{\alpha|_I}$ includes the whole
function $g_{J,T_J}^{\alpha|_J}$ whenever that group occurs. Repeating this through the dyadic lengths proves \eqref{restrictiontoI}. In particular, if two squares $Q,Q'$
give the same $(I,T)$ and both restrictions are nonzero, then
$$
 (g_Q^\alpha)_I=(g_{Q'}^\alpha)_I=g_{I,T}^{\alpha|_I}.
$$

To see (ii), fix $\alpha$, $Q$ such that $N_Q^\alpha(I) \neq 0$. If $I=a_0$, then $N_Q^\alpha(I) =1$. If $|I|=a_i$, $i\geq1$, $Q \subset T$ and $(I,T)$ belongs to a group given by $\alpha=(\alpha', b_i)$ then by definition we have that $$2^{b_i}\leq N_Q^\alpha(I)<2^{b_i+1}.$$
If $a_i\leq|I|<a_{i+1}$, divide $I$ into arcs of length $a_i$. There are at most
$$
 \frac{|I|}{a_i}\leq\frac{a_{i+1}}{a_i}\leq R^{\wt}
$$
such arcs. Therefore $2^{b_i}\leq N_Q^\alpha(I)<2^{b_i+1}R^{\wt}$. This gives \eqref{Normalizedsquares}.

To see (iii), let $R^{-1/2}\leq t\leq1$ and apply Cauchy-Schwarz and H\"older to get
\begin{align*}
 \EE_{g_Q}(t,Q)
 &=\int_Q\Big(\sum_{I\in\Part_t}\Big|\sum_\alpha(g_Q^\alpha)_I\Big|^2\Big)^{p/2}\\
 &\leq M^{p/2}\int_Q\Big(\sum_{I\in\Part_t}\sum_\alpha|(g_Q^\alpha)_I|^2\Big)^{p/2}\\
 &\leq M^{p-1}\sum_\alpha\EE_{g_Q^\alpha}(t,Q).
\end{align*}
To see (iv), we repeat the observation that for a fixed $Q$, each canonical wave packet belongs to
only one group $\alpha$. So either $(g_Q^\alpha)_\theta=(g_Q)_\theta$ or $(g_Q^\alpha)_\theta=0$.
Therefore,
$$
 \sum_\alpha|(g_Q^\alpha)_\theta|^2=|(g_Q)_\theta|^2.
$$
Since $p/2\geq1$,
$$
 \sum_\alpha\Big(\sum_\theta|(g_Q^\alpha)_\theta|^2\Big)^{p/2}
 \leq\Big(\sum_{\alpha,\theta}|(g_Q^\alpha)_\theta|^2\Big)^{p/2}
 =\Big(\sum_\theta|(g_Q)_\theta|^2\Big)^{p/2}.
$$
Integrating with respect to the weight $W$ gives (iv).
\end{proof} 
We want to estimate $\EE_{f^\lambda}(t,Q)$ over each $Q$. We will apply Lemma~\ref{SimultaneousNormalization} to $f^\lambda$. First, define $f_{I,T}$ recursively as in \eqref{recursivelyg}. At the canonical length take the corresponding
wave packet $f_{\theta,T}$. For a dyadic interval $I$, and $T\in\TT(I)$, define
\begin{equation}\label{recursivef}
 f_{I,T}=\sum_{\substack{J\subset I,\ J\text{ dyadic}\\|J|=|I|/2,\ T\subset T_J}}f_{J,T_J},
 \qquad f_Q:=f_{[0,1],Q}.
\end{equation}
Note that, in general, $\sum_{Q}f_{Q}\neq f^{\lambda}.$ This is because one wave packet $f_{\theta,T_\theta}$ could be in several different $Q$'s. To deal with this issue, we introduce another parameter $l\in\mathbb Z^2$.

For each $Q$, let $T_\theta(Q)$ be the canonical tube selected in the construction of $f_Q$, so that $(f_Q)_\theta=f_{\theta,T_\theta(Q)}$. For $l=(l_1,l_2)\in\mathbb Z^2$, $T+l$ denotes the tube obtained by translating $T$ by $l_1$ tube widths and $l_2$ tube lengths in its two directions. For each $\theta$, and  $l\in\mathbb Z^2$, define
$$(f_Q^l)_\theta=\begin{cases}
f_{\theta,T_\theta(Q)+l},&T_\theta(Q)+l\in\TT_{\theta,\lambda},\\
 0,&\text{otherwise},
 \end{cases}
 \qquad f_Q^l=\sum_\theta(f_Q^l)_\theta. $$
Now we recall $f_{\theta,T}=\psi_{\theta,T}f_\theta$ and that $\psi_{\theta,T}$ is rapidly decaying
away from tube $T$. We only consider $|l|_\infty\leq R^{\omega}$. There are at most
$CR^{2\omega}$ many such $l\in\mathbb Z^2$. Let
$$
 f^\lambda=\sum_{|l|_\infty\leq R^{\omega}}f_Q^l+e_Q.
$$
Therefore for every $Q$, we have
$$
 \EE_{f^\lambda}(t,Q\cap B_R)\lesssim R^{2\omega(p-1)}
 \sum_{|l|_\infty\leq R^{\omega}}\EE_{f_Q^l}(t,Q)+\EE_{e_Q}(t,Q\cap B_R).
$$
Summing over all squares, we get
\begin{equation}\label{SumoverQ}
 \EE_{f^\lambda}(t,B_R)\lesssim R^{2\omega(p-1)}\sum_Q\sum_{|l|_\infty\leq R^{\omega}}
 \EE_{f_Q^l}(t,Q)+\sum_Q\EE_{e_Q}(t,Q\cap B_R).
\end{equation}
Since $\psi_{\theta,T}$ decays rapidly outside $T$, and
$Q\subset C(1+\log R)T_\theta(Q)$, for $x\in Q$ we have
$$
 |(e_Q)_\theta(x)|
 \leq |f_\theta(x)|\sum_{|l|_\infty>R^{\omega}}\psi_{\theta,T_\theta(Q)+l}(x)
 \leq C_B R^{-B}|f_\theta(x)|,
$$
where $B$ is chosen sufficiently large. Cauchy-Schwarz over the at most $ \sim R^{1/2}$ canonical arcs in each $t$-arc gives
$$
 \sum_{I\in\Part_t}|(e_Q)_I|^2\lesssim R^{1/2-2B}\sum_\theta|f_\theta|^2.
$$
Raising to $p/2$, integration, and summing over $Q$ gives
$$
 \sum_Q\EE_{e_Q}(t,Q\cap B_R)\lesssim R^{-50}\EE_f(R^{-1/2},B_R).
$$
 Hence from \eqref{SumoverQ} we have
\begin{equation}\label{Sumoverl}
 \EE_{f^\lambda}(t,B_R)\lesssim R^{2\omega(p-1)}\sum_Q\sum_{|l|_\infty\leq R^{\omega}}
 \EE_{f_Q^l}(t,Q)+R^{-50}\EE_f(R^{-1/2},B_R).
\end{equation}
Now we will use \eqref{Sumoverl} and Lemma~\ref{SimultaneousNormalization} for each fixed $l$, simultaneously
over all the squares. For each canonical arc $\theta$ and $T\in\TT(\theta)$, let $g_{\theta,T}$ be the retained packet $f_{\theta,T+l}$, or zero.  Use the lemma with $\wt=\omega$ to get
$$
 f_Q^l=\sum_\alpha f_Q^{l,\alpha},
$$
where $\alpha$ is an $L$-tuple, $L\lesssim1/\omega$, and there are at most
$M\leq(C(1+\log R))^{C/\omega}$ tuples. By Lemma~\ref{SimultaneousNormalization}(iii), we have
\begin{equation}\label{SumoverQlalpha}
 \EE_{f^\lambda}(t,B_R)\lesssim R^{2\omega(p-1)}M^{p-1}
 \sum_{|l|_\infty\leq R^{\omega}}\sum_\alpha\sum_Q\EE_{f_Q^{l,\alpha}}(t,Q)
 +R^{-50}\EE_f(R^{-1/2},B_R).
\end{equation}
We will now focus on estimating $\sum_Q\EE_{f_Q^{l,\alpha}}(t,Q)$ for fixed $\alpha$ and $l$.

\medskip\noindent\textbf{The two cases:}
Now fix $\lambda,l,\alpha$ and let
$$
 A_Q=\{\theta:(f_Q^{l,\alpha})_\theta\ne0\},\qquad
 N_Q^{l,\alpha}(I)=\#\{\theta\in A_Q:\theta\subset I\}.
$$
We assign a square $Q$ to Case 1 or Case 2 depending on $N_Q^{l,\alpha}(I)$. There are the following
two cases here.

\medskip\noindent\textbf{Case 1: sparse above the cutoff.}
For every dyadic interval $I_r$ with $r_*\leq r\leq1$,
\begin{equation}\label{Case1}
 N_Q^{l,\alpha}(I_r)\leq(R^{1/2}r)^{d-\bt}.
\end{equation}
\textbf{Case 2: a dense interval above the cutoff.}
There is a dyadic interval $I_\rho$, $\rho\geq r_*$, such that
\begin{equation}\label{Case2}
 N_Q^{l,\alpha}(I_\rho)>(R^{1/2}\rho)^{d-\bt}.
\end{equation}
\medskip\noindent\textbf{Case 1: Dimension induction}

Fix a Case 1 square $Q$. Let $f_Q^{l,\alpha}=h'_Q$. We will estimate $\EE_{h'_Q}(t,Q)$.
We partition the parabola into at most $CR^\kappa$ sets $P_i$, independently of $Q$, so that each dyadic
$r_*$-arc contains at most one canonical arc from each $P_i$. We have
$$
 \PP=P_1\sqcup\cdots\sqcup P_M,\qquad M\leq CR^\kappa.
$$
Let
$$
 h'_{Q,P_i}=\sum_{\theta\subset P_i}(h'_Q)_\theta,\qquad h'_Q=\sum_i h'_{Q,P_i}.
$$
The active arcs of each $h'_{Q,P_i}$ satisfy
\begin{equation}\label{Frostman}
 \#\{\theta\in A_Q:\theta\subset P_i\cap I_r\}\lesssim(R^{1/2}r)^{d-\bt},
 \qquad R^{-1/2}\leq r\leq1.
\end{equation}
For $r\geq r_*$, this follows from \eqref{Case1}. For $R^{-1/2}\leq r<r_*$, the dyadic interval
$I_r$ lies in an $r_*$-arc and contains at most one active arc from $P_i$. For the square functions, applying H\"older's inequality twice gives
\begin{equation}\label{partition-parabola}
 \EE_{h'_Q}(t,Q)\lesssim R^{(p-1)\kappa}\sum_i\EE_{h'_{Q,P_i}}(t,Q).
\end{equation}
We pay this price $R^{(p-1)\kappa}$ once, and then fix $i$ and put $h_Q=h'_{Q,P_i}$.
At the scale $R^{1/2}$, the canonical $R^{-1/2}$-arcs are the smallest caps, and \eqref{Frostman}
supplies the required Frostman hypothesis. The $\st$-Assouad dimension condition at lengths at least $R^{-1/4}$ is inherited from the original set. Applying the dimension induction hypothesis to each $h_Q$ with $t=1$ gives
$$
 \int_Q|h_Q|^p\lesssim_\epsilon R^{(\sigma-e(d-\bt))/2}
 \sum_{\substack{a\text{ dyadic}\\R^{-1/4}\leq a\leq1}}\sum_{|I|=a}
 \int_{\R^2}W_Q\Big(\sum_{\substack{J\subset I\\a|J|=R^{-1/2}}}|(h_Q)_J|^2\Big)^{p/2}.
$$
The sum on the right is $M_{h_Q}(R^{1/2},Q)$. Similarly we can use the induction hypothesis for
$\EE_{h_Q}(t,Q)$ as well. The term corresponding to $a=1$ is
$$
 \int W_Q\Big(\sum_\theta|(h_Q)_\theta|^2\Big)^{p/2}.
$$
Since every nonzero $(h_Q)_\theta$ is one packet $\psi_{\theta,T}f_\theta$, its modulus is at most
$|f_\theta|$. Summing $W_Q$ over the disjoint squares and applying Proposition~\ref{squarefunction} to
the original $f$ gives
$$
 \sum_Q\int W_Q\Big(\sum_\theta|(h_Q)_\theta|^2\Big)^{p/2}
 \lesssim\int W_{B_R}\Big(\sum_{\theta\subset P_i}|f_\theta|^2\Big)^{p/2}
 \lesssim_\epsilon M_f(R,B_R).
$$
So for the last term we have already reduced the constant from $\sigma$ to $(\sigma-e(d-\bt))/2$.
We also approximate the terms near the last term, i.e., $a$ is close to 1 and thus $|J|$ is close to
$R^{-1/2}$, by the last term. See Lemma~\ref{Nearendterms}.

For $a$ much smaller than 1, we would regroup many squares. Our key strategy here would be to regroup
$Q$ in a rectangle $T\in\TT(I)$ and sum over the integral corresponding to the $I$-arc in the above sum.
For a fixed $(I,T)$, put
$$
 h_{I,T}=\big(f_{I,T}^{l,\alpha|_I}\big)_{P_i}.
$$
Recall $h_{[0,1],Q}=h_Q$. By \eqref{restrictiontoI}, whenever the restriction of $h_Q$ to $I$ corresponding
to $(I,T)$ is nonzero, it is $h_{I,T}$. Also, note that if for two squares $Q,Q'$, $h_Q$ and $h_{Q'}$
have the packets (either they have all or none) corresponding to $(I,T)$, then
$$
 (h_Q)_I=(h_{Q'})_I=h_{I,T}.
$$
For $|I|=a$ and $R^{-1/2}\leq b\leq a$, and a spatial region $\Omega$, define
$$
 F_{h_Q}(I,b,\Omega)=\int_\Omega\Big(\sum_{\substack{J\subset I\\|J|=b}}|(h_Q)_J|^2\Big)^{p/2},
 \quad
 F_{h_Q}(I,b,W_\Omega)=\int W_\Omega\Big(\sum_{\substack{J\subset I\\|J|=b}}|(h_Q)_J|^2\Big)^{p/2}.
$$
The notation $F_{h_{I,T}}$ has the same meaning, with $h_{I,T}$ in place of $h_Q$.
For $T\in\TT(I)$, choose $W_T$, a smooth approximation of $1_T$ such that its Fourier support lies in a fixed dilation of its dual rectangle. Then
\begin{equation*}
 F_{h_{I,T}}(I,b,T)\leq\int\Big(\sum_{\substack{J\subset I\\|J|=b}}
 |W_T(h_{I,T})_J|^2\Big)^{p/2}.
\end{equation*}
We have $W_T(h_{I,T})_J=\sum_{\theta\subset J}W_T(h_{I,T})_\theta$. We recall some Fourier identities.
$$
 \widehat{W_T(h_{I,T})_\theta}=\widehat W_T*\widehat{(h_{I,T})_\theta},\qquad
 \supp\widehat{W_T(h_{I,T})_\theta}
 \subset\supp\widehat{(h_{I,T})_\theta}+\supp\widehat W_T.
$$
For any two points on the arc $I$, the direction of the normals changes by an angle at most $\sim a$. Thus $W_T(h_{I,T})_\theta$ is Fourier supported in an $O(R^{-1/2}a)$ normal neighbourhood of a dilation of $\theta$. Now we perform the standard parabolic rescaling here. We rescale the arc $I$ to $\PP$.
Let $I=[\xi_0,\xi_0+a]$. The parabolic changes of variables are 
$$ X=\frac{x-\xi_0}{a}, \qquad Y= \frac{y-2x\xi_0+\xi_0^2}{a^2} .$$
This rescaling takes an $O(R^{-1/2}a)$ normal neighborhood of an arc $\theta$, to a $R^{-1/2}a^{-1}$ ball and it takes any arc of size $r$ to an arc of size $ra^{-1}$. On the spatial side, the rectangle $T \in \mathcal{T}(I)$ becomes a square of side $S_{I}:=R^{1/2}a$. Therefore $F_{h_{I,T}}(I,b,T)$ can be estimated by using our induction hypothesis at scale $S_I$. Then we undo the parabolic rescaling. The Jacobian factor on both sides is the same and
hence it cancels. Define
\begin{equation}\label{Icost}
 C(a,b):=\begin{cases}(R^{1/2}b)^{\sigma-e(d-\bt)},&b>\sqrt{R^{-1/2}a},\\
 1,&R^{-1/2}\leq b\leq\sqrt{R^{-1/2}a},\end{cases}
\end{equation}
\begin{equation}\label{Urange}
 U(a,b):=\begin{cases}
 \{u:\sqrt{R^{-1/2}a}\leq u\leq a,\ u\text{ dyadic}\},&b>\sqrt{R^{-1/2}a},\\
 \{u:R^{-1/2}a/b\leq u\leq a,\ u\text{ dyadic}\},&b\leq\sqrt{R^{-1/2}a}.
 \end{cases}
\end{equation}
We obtain
\begin{equation}\label{Rescale}
 F_{h_{I,T}}(I,b,W_T)\lesssim_\epsilon C(a,b)\sum_{u\in U(a,b)}
 \sum_{\substack{K\subset I\\|K|=u}}F_{h_{I,T}}\Big(K,\frac{R^{-1/2}a}{u},W_T\Big).
\end{equation}
If $b/a>S_I^{-1/2}$, then we have applied \eqref{GaininExponent} at dimension $d-\tilde{\beta}$. By induction hypothesis,
its factor is $(S_Ib/a)^{\sigma-e(d-\tilde{\beta})}
 =(R^{1/2}b)^{\sigma-e(d-\tilde{\beta})}$.
If $b/a\leq S_I^{-1/2}$, we use Proposition~\ref{squarefunction} instead. Its outer lengths, after scaling back, start at $R^{-1/2}a/b$. In both cases, an outer length $u$ has inner length $R^{-1/2}a/u$. 

We will now regroup the squares. By \eqref{restrictiontoI}, either the restriction of $h_Q$ at the fixed $(I,T)$ is zero or it is the same function $h_{I,T}$. Therefore,
$$
 \sum_QF_{h_Q}(I,b,W_Q)
=\int\Big(\sum_QW_Q\Big)\Big(\sum_{\substack{J\subset I\\|J|=b}}|(h_{I,T})_J|^2\Big)^{p/2},
$$
where the sum is over the squares with this nonzero restriction.
These disjoint squares lie in
$C(1+\log R)T$. Thus
$$
 \sum_Q W_Q\lesssim(\log R)^C W_T.
$$
Therefore,
$$
 \sum_QF_{h_Q}(I,b,W_Q)\lesssim (\log R)^C F_{h_{I,T}}(I,b,W_T).
$$
At subsequent steps the same argument gives
$$
 \sum_{\substack{T\in\TT(I)\\T\subset T_J}}W_T\lesssim(\log R)^C W_{T_J}.
$$
Thus each regrouping step only costs a fixed logarithmic power.

The next lemma helps us stop the algorithm near the end terms and eventually limits the number of the steps, independently of $R$.
\begin{lemma}[Near-end estimate]\label{Nearendterms}
Let $|I|=a$, $uv=R^{-1/2}a$, $\sqrt{R^{-1/2}a}\leq u\leq a$, and $u\geq aR^{-\nu}$.
For every nonnegative weight $W$,
$$
 \sum_{\substack{K\subset I\\|K|=u}}F_{h_{I,T}}(K,v,W)
 \lesssim R^{p\nu/2}\int W\Big(\sum_{\theta\subset I}|(h_{I,T})_\theta|^2\Big)^{p/2}.
$$
The same estimate holds with $h_Q$ in place of $h_{I,T}$.
\end{lemma}
\begin{proof}
Each $v$-arc contains at most $v/R^{-1/2}=a/u\leq R^\nu$ canonical arcs. Cauchy-Schwarz gives
$$
 |(h_{I,T})_J|^2\leq R^\nu\sum_{\theta\subset J}|(h_{I,T})_\theta|^2.
$$
The $K$-arcs partition $I$ and $p/2\geq1$, so
\begin{align*}
 \sum_{\substack{K\subset I\\|K|=u}}F_{h_{I,T}}(K,v,W)
 &\leq R^{p\nu/2}\int W\sum_{\substack{K\subset I\\|K|=u}}
 \Big(\sum_{\theta\subset K}|(h_{I,T})_\theta|^2\Big)^{p/2}\\
 &\leq R^{p\nu/2}\int W\Big(\sum_{\theta\subset I}|(h_{I,T})_\theta|^2\Big)^{p/2}.
\end{align*}
\end{proof}
Let us recall what we are doing. Our goal is to estimate $\EE_{h_Q}(t,Q)$ for all Case 1 squares $Q$.
Starting at $(a_0,b_0)=(1,t)$, \eqref{Rescale} gives
$$
 \EE_{h_Q}(t,Q)\lesssim_\epsilon C(1,t)\sum_{u\in U(1,t)}\sum_{|K|=u}
 F_{h_Q}(K,R^{-1/2}/u,W_Q).
$$
When $u\geq R^{-\kappa}$, we use Lemma~\ref{Nearendterms} with $\nu=\kappa$, and the branch is stopped
when this estimate is used. So this price of $R^{\kappa p/2}$ is paid only once along that branch.
For small $u$, let $K$ be a $u$-arc. We regroup the $Q$'s into rectangles in $\TT(K)$, sum their
weights as above, and apply \eqref{Rescale}. Use Lemma~\ref{Nearendterms} again and continue with regrouping.

We started with $(a_0,b_0)=(1,t)$, where $R^{-1/2}<t\leq1$. Then for every pair $(a_1,b_1)$, we get
terms $F_{h_Q}(K,b_1,W_Q)$, where $a_1\in U(a_0,b_0)$, $a_1b_1=R^{-1/2}a_0$, and $|K|=a_1$.
Similarly, at the $j$th step and a pair $(a_j,b_j)$, after applying \eqref{Rescale}, we get the length
$a_{j+1}\in U(a_j,b_j)$. If $a_{j+1}\geq a_jR^{-\kappa}$, stop by Lemma~\ref{Nearendterms}.
Every continuing step therefore satisfies
\begin{equation}\label{next-step}
 a_{j+1}<a_jR^{-\kappa},\qquad b_{j+1}=\frac{R^{-1/2}a_j}{a_{j+1}}.
\end{equation}
In particular, $R^{-1/2}\leq b_{j+1}\leq a_{j+1}$. At every step we also have the induction factor
$C(a_j,b_j)$, which is at most $(R^{1/2}b_j)^{\sigma-e(d-\bt)}$.

After $j$ continuing steps, $a_j<R^{-j\kappa}$, and anyway $a_j\geq R^{-1/2}$.
Indeed, once $a_j\leq R^{-1/2}R^{2\kappa}$, every $a_{j+1}$ satisfies
$$
 a_{j+1}\geq\sqrt{R^{-1/2}a_j}\geq a_jR^{-\kappa}.
$$
So we stop by using Lemma~\ref{Nearendterms}. Thus a bound for the number of applications is
\begin{equation}\label{numberofinduction}
 D:=\Big\lceil\frac1{2\kappa}\Big\rceil+1.
\end{equation}
This is independent of $R$, it only depends on $N$. Note that this is a maximum number. The number of
times we use induction would depend on the branch. For example, consider the branch where we have the first-term for every step, that is at $j^{th}$-step $a_j=R^{-1/2+1/2^{j}}$ and $a_{j+1}=R^{-1/2+1/{2^{j+1}}}$. So we stop after at most $N$-steps. For any branch which stops after $m \leq D$ steps, the product of its induction factor is $\prod_{j=0}^m C(a_j,b_j) $. Using $(a_0,b_0)=(1,t)$, \eqref{Icost} and \eqref{next-step}, we have
\begin{align} \label{telescope}
 \prod_{j=0}^mC(a_j,b_j)
 &\leq(R^{1/2}t)^{\sigma-e(d-\bt)}\prod_{j=1}^m(a_{j-1}/a_j)^{\sigma-e(d-\bt)}\notag \\
 &=\Big(\frac{R^{1/2}t}{a_m}\Big)^{\sigma-e(d-\bt)}
 =(Rt)^{\sigma-e(d-\bt)}(R^{1/2}a_m)^{-(\sigma-e(d-\bt))} \leq(Rt)^{\sigma-e(d-\bt)}.
 \end{align}
This holds for every intermediate choice. The applications of Proposition~\ref{squarefunction} replace some factors by 1, improving this bound. At a last pair $(I,T)$, use $|(h_{I,T})_\theta|\leq|f_\theta|$.
Summing first over the rectangles and their weights, and then over the disjoint last frequency arcs,
we get, for each fixed sequence of lengths,
$$
 \sum_I\sum_T\int W_T\Big(\sum_{\theta\subset I}|(h_{I,T})_\theta|^2\Big)^{p/2}
 \lesssim(\log R)^C\sum_I\int W_{B_R}
 \Big(\sum_{\theta\subset I\cap P_i}|f_\theta|^2\Big)^{p/2}.
$$
Finally use \eqref{partition-parabola} to sum over $i$ and use $p/2\geq1$, so the sum of these integrals is at most
the one with all $\theta$. The product of all induction factors is bounded by \eqref{telescope}.
Then we use Proposition~\ref{squarefunction} to bound the last square function by $M_f(R,B_R)$. We obtain
\begin{align*}
 \sum_{Q\text{ in Case 1}}\EE_{h'_Q}(t,Q)
& \lesssim_{\epsilon, D}
 (Rt)^{\sigma-e(d-\tilde{\beta})}R^{(p-1)\kappa+p\kappa/2} \sum_{i} \sum_I\int W_{B_R}
\left(\sum_{\theta\subset I \cap P_i}|f_\theta|^2\right)^{p/2} \\
& \lesssim_{\epsilon, D} (Rt)^{\sigma-e(d-\tilde{\beta})}R^{(p-1)\kappa+p\kappa/2} \sum_I\int W_{B_R}
\left(\sum_{\theta}|f_\theta|^2\right)^{p/2} \\
& \lesssim_{\epsilon} (Rt)^{\sigma-e(d-\tilde{\beta})}R^{(p-1)\kappa+p\kappa/2} M_{f}(R, B_R)
\end{align*}
Using $p\leq6$ and $Rt\geq R^{1/2}$, we obtain
\begin{equation}\label{sparse-complete}
 \sum_{Q\text{ in Case 1}}\EE_{h'_Q}(t,Q)
 \lesssim_\epsilon(Rt)^{\sigma-e(d-\bt)+16\kappa}M_f(R,B_R).
\end{equation}
Here we have combined all fixed logarithmic powers and local error powers into $R^\epsilon$ by
choosing the exponent in each application sufficiently small.

\medskip\noindent\textbf{Case 2: A near-full interval}

In this case put $h_Q=h'_Q=f_Q^{l,\alpha}$, without restricting to $P_i$. For a fixed $(I,T)$, put
$h_{I,T}=f_{I,T}^{l,\alpha|_I}$. A Case 2 square satisfies \eqref{Case2}. Apply Lemma~\ref{NearfullnessLemma} with $S=R^{1/2}$,
$c=2\kappa$, and the active canonical arcs of $h_Q$. The strict inequality in \eqref{Case2}
gives a Frostman exponent strictly larger than $d-\bt$. We obtain
$\rho_0>R^{-1/2+c_\eta\kappa}$ and $d_0>d-\bt$ such that
\begin{equation}\label{Fullness}
 N_Q^{l,\alpha}(I_{\rho_0})\geq(R^{1/2}\rho_0)^{d_0}\quad\text{for some }I_{\rho_0},
\end{equation}
and
\begin{equation}\label{Near-fullness}
 N_Q^{l,\alpha}(I_r)\lesssim(R^{1/2}\rho_0)^\eta(R^{1/2}r)^{d_0},
 \qquad R^{-1/2}\leq r\leq\rho_0,
\end{equation}
for every arc in this range. This is where we use the simultaneous normalization. By
Lemma~\ref{SimultaneousNormalization}(ii), every active arc $J$ of length $\rho_0$ also satisfies
$$
 N_Q^{l,\alpha}(J)\geq(2R^\omega)^{-1}(R^{1/2}\rho_0)^{d_0}.
$$
The scale $\rho_0$ depends on $Q$. We group the Case 2 squares according to the dyadic value of
$\rho_0$. There are $O(\log R)$ such values. Hence summing over all such groups only costs a fixed
power of $\log R$. 

Now let us fix a scale $\rho_0$. We use the same rectangles, rescaling, and regrouping as in Case 1,
but apply \eqref{sigma}, without the dimension improvement. For an interval $I$ of length $a$, use the rectangles $T\in\TT(I)$ and weights $W_T$ just as in Case 1.
Their dimensions are $R^{1/2}\times R^{1/2}a^{-1}$. Parabolic rescaling sends $T$ to a square of side
comparable to $R^{1/2}a$ and the canonical $R^{-1/2}$-arcs to $R^{-1/2}a^{-1}$-caps. We will have
\begin{equation}\label{rescale2}
 F_{h_{I,T}}(I,b,W_T)\lesssim_\epsilon C(a,b)\sum_{u\in U(a,b)}
 \sum_{\substack{K\subset I\\|K|=u}}F_{h_{I,T}}\Big(K,\frac{R^{-1/2}a}{u},W_T\Big),
\end{equation}
where
$$
 C(a,b)=\begin{cases}(R^{1/2}b)^\sigma,&b>\sqrt{R^{-1/2}a},\\
 1,&R^{-1/2}\leq b\leq\sqrt{R^{-1/2}a},\end{cases}
$$
and $U(a,b)$ is as in \eqref{Urange}. Note that the exponent of $R^{1/2}b$ is $\sigma$ here instead
of $\sigma-e(d-\bt)$ in Case 1. Just as in Case 1, we start from $(a_0,b_0)=(1,t)$ and at the $j$th
step and a pair $(a_j,b_j)$, after applying \eqref{rescale2}, we get
\begin{equation}\label{next-step2}
 a_{j+1}\in U(a_j,b_j),\qquad b_{j+1}=\frac{R^{-1/2}a_j}{a_{j+1}}.
\end{equation}
The same telescoping calculation gives
\begin{equation}\label{telescope2}
 \prod_{i=0}^j C(a_i,b_i)
 \leq(R^{1/2}t)^\sigma\prod_{i=1}^j(a_{i-1}/a_i)^\sigma
 =\Big(\frac{R^{1/2}t}{a_j}\Big)^\sigma
 =(Rt)^\sigma(R^{1/2}a_j)^{-\sigma}.
\end{equation}
The gain in the exponent in this case comes from the termination at scale $\rho_0$.
Let $\nu>0$ be chosen later. If $a_{j+1}\geq a_jR^{-\nu}$, stop by Lemma~\ref{Nearendterms}, with cost
$R^{p\nu/2}$. Otherwise continue until the first step where we cross $\rho_0$, i.e.,
$a_j\geq\rho_0$ and $a_{j+1}\leq\rho_0$.
If Lemma~\ref{Nearendterms} stops the branch before the final estimate on $\rho_0$ is used, its $a_j$ length
is at least $\rho_0$. By \eqref{telescope2}, its factor from induction, apart from $R^{p\nu/2}$, is at most
$$
 (Rt)^\sigma(R^{1/2}\rho_0)^{-\sigma}\leq(Rt)^{\sigma-c_\eta\kappa\sigma}.
$$
Every remaining branch reaches $\rho_0$, since each continuing length decreases by a factor greater
than $R^\nu$. Let the $j$th step be such that $b_{j+1}\leq a_{j+1}\leq\rho_0$ and $a_j\geq\rho_0$.
Partition the interval $I$ of length $a_j$ into arcs $J$ of length $\rho_0$. Since $p/2\geq1$,
 \begin{align}\label{merge}
 \sum_{\substack{K\subset I\\|K|=a_{j+1}}}F_{h_{I,T}}(K,b_{j+1},W_T)
 &=\sum_{\substack{J\subset I\\|J|=\rho_0}}\sum_{\substack{K\subset J\\|K|=a_{j+1}}}
 \int W_T\Big(\sum_{\substack{L\subset K\\|L|=b_{j+1}}}|(h_{I,T})_L|^2\Big)^{p/2}\notag \\
 &\leq\sum_{\substack{J\subset I\\|J|=\rho_0}}
 \int W_T\Big(\sum_{\substack{L\subset J\\|L|=b_{j+1}}}|(h_{I,T})_L|^2\Big)^{p/2}\notag \\
 &=\sum_{\substack{J\subset I\\|J|=\rho_0}}F_{h_{I,T}}(J,b_{j+1},W_T).
 \end{align}
 Now we regroup the rectangles $T\in\TT(I)$ into the rectangles in $\TT(J)$. Let $T_J$ be the rectangle
corresponding to the $J$-arc. By \eqref{restrictiontoI}, we have $(h_{I,T})_J=h_{J,T_J}$ whenever this restriction
is nonzero. Just as in Case 1, we get 
$$
 \sum_{\substack{T\in\TT(I)\\T\subset T_J}}F_{h_{I,T}}(J,b_{j+1},W_T)
 \lesssim_\epsilon F_{h_{J,T_J}}(J,b_{j+1},W_{T_J}).
$$
Now rescale each $J$-arc to a unit arc. The arc of length $b_{j+1}$ becomes an arc of length
$b_{j+1}/\rho_0$, and on the spatial side a rectangle in $\TT(J)$ becomes a square of comparable side $R^{1/2}\rho_0$. Therefore the induction factor is at most
$(R^{1/2}\rho_0 b_{j+1}/\rho_0)^\sigma=(R^{1/2}b_{j+1})^\sigma$.
If after rescaling the hypothesis of Proposition~\ref{squarefunction} is satisfied, its contribution is
instead 1. Therefore we get
$$
 F_{h_{J,T_J}}(J,b_{j+1},W_{T_J})\lesssim_\epsilon(R^{1/2}b_{j+1})^\sigma
 \sum_{u\in U(\rho_0,b_{j+1})}\sum_{\substack{K\subset J\\|K|=u}}
 F_{h_{J,T_J}}\Big(K,\frac{R^{-1/2}\rho_0}{u},W_{T_J}\Big).
$$

Now we use Lemma~\ref{Nearfullcase}. Fix a Case 2 square $Q$ whose nonzero restriction gives
$(h_Q)_J=h_{J,T_J}$. By \eqref{Fullness} and \eqref{Near-fullness}, the rescaled function satisfies the hypothesis of that lemma with $S=R^{1/2}\rho_0$ and exponent $d_0$. Its smallest arcs are the canonical arcs and the wave packets have supremum $\lesssim\lambda$ by local constancy and \eqref{amplitude}. Thus, for every $u \in U(\rho_0,b_{j+1})$, we get
 \begin{align}\label{allfactors}
 \sum_{\substack{K\subset J\\|K|=u}}F_{h_{J,T_J}}\Big(K,\frac{R^{-1/2}\rho_0}{u},W_{T_J}\Big)
 &\lesssim\lambda^p N_Q^{l,\alpha}(J)S^{\eta(p-2)+d_0(p/2-1)}|T_J|\\
 &\lesssim R^{\omega(p/2-1)}S^{4\eta}\lambda^p\big(N_Q^{l,\alpha}(J)\big)^{p/2}|T_J|.
 \end{align}

The Jacobian takes the factor $S^2$ in Lemma~\ref{Nearfullcase} to $|T_J|$.
The last inequality uses $R^{-\omega}S^{d_0}\lesssim N_Q^{l,\alpha}(J)$ and $2\leq p\leq 6$. Finally we use the original function $f$.
Let $f_{\theta,T}$ be a selected packet in $h_{J,T_J}$. By \eqref{amplitude},
$$
 \lambda^2|T|\leq\int|f_\theta|^2\omega_T.
$$
By \eqref{nestedTubes} and $|l|_\infty\leq R^\omega$, we have
$T_J\subset C(1+\log R+|l|_\infty)T\subset CR^\omega T$ for sufficiently large $R$.
For $x\in T_J$, compare $\omega_T$ with the weight of the canonical $\theta$-tube containing $x$.
The tubes have the same dimensions, and their centres differ by at most $CR^\omega$ tube widths and tube lengths. Thus comparing the weights costs at most $R^{C\omega}$. Summing over the selected directions gives
$$
 \lambda^2N_Q^{l,\alpha}(J)
 \lesssim R^{C\omega}\sum_{\theta\subset J}\sum_{T\in\TT(\theta)}
 \left[\frac1{|T|}\int|f_\theta|^2\omega_T\right]1_T(x),\qquad x\in T_J.
$$
Raise to $p/2$, integrate over $T_J$, and sum over the rectangles and the disjoint $J$-arcs.
For fixed $J$, its rectangles belong to the usual tiling. Every contributing rectangle contains a contributing square $Q$ up to the enlargement in \eqref{nestedTubes}, so these rectangles lie in $C(1+\log R)B_R$.
Therefore, for each fixed sequence of lengths, $p/2\geq1$ and \eqref{TubeEstimates} give
$$
 \begin{aligned}
 \sum_{J,T_J}\lambda^p\big(N_Q^{l,\alpha}(J)\big)^{p/2}|T_J|
 &\lesssim_\epsilon R^{C\omega}\int W_{B_R}(x)
 \Big(\sum_\theta\sum_{T\in\TT(\theta)}
 \Big[|T|^{-1}\int|f_\theta|^2\omega_T\Big]1_T(x)\Big)^{p/2}\,dx\\
 &\lesssim_\epsilon R^{C\omega}M_f(R,B_R).
 \end{aligned}
$$

Combining this with \eqref{allfactors} and \eqref{telescope2}, the factor for a branch reaching $\rho_0$ is at most
$$
 \begin{aligned}
 &R^{C\omega}\Big(\frac{R^{1/2}t}{a_j}\Big)^\sigma
 (R^{1/2}b_{j+1})^\sigma (R^{1/2}\rho_0)^{4\eta}\\
 &\qquad=R^{C\omega}(Rt)^\sigma(R^{1/2}a_{j+1})^{-\sigma}
 (R^{1/2}\rho_0)^{4\eta}\\
 &\qquad\leq R^{C\omega}(Rt)^\sigma(R^{1/2}\rho_0)^{-\sigma/2+4\eta}.
 \end{aligned}
$$
Here we have included $R^{\omega(p/2-1)}$ in $R^{C\omega}$, and used
$$
a_{j+1}\geq\sqrt{R^{-1/2}a_j}\geq\sqrt{R^{-1/2}\rho_0}.
$$
Choose
\begin{equation}\label{Chooseeta}
 0<\eta<\min\{1/4,\sigma/16\}.
\end{equation}
Since $R^{1/2}\rho_0>R^{c_\eta\kappa}$ and $Rt\leq R$, we get
$$
 (Rt)^\sigma(R^{1/2}\rho_0)^{-\sigma/2+4\eta}
 \leq(Rt)^{\sigma-c_\eta\kappa\sigma/4}.
$$
Every continuing length decreases by a factor greater than $R^\nu$ and is at least $R^{-1/2}$.
Thus there are at most $\lceil1/(2\nu)\rceil+2$ applications. The choices of $\rho_0$ and the lengths therefore cost only a fixed power of $\log R$.
For a branch stopped by Lemma~\ref{Nearendterms}, the gain was already obtained above, and its additional factor is $R^{p\nu/2}\leq(Rt)^{6\nu}$.
Absorbing the fixed logarithmic powers into $R^\epsilon$ and using $R^{C\omega}\leq(Rt)^{2C\omega}$, we obtain, after enlarging $C$,
\begin{equation}\label{dense-complete}
 \sum_{Q\text{ in Case 2}}\EE_{h_Q}(t,Q)
 \lesssim_\epsilon(Rt)^{\sigma-c_\eta\kappa\sigma/4+6\nu+C\omega}M_f(R,B_R).
\end{equation}

\medskip\noindent\textbf{Closing the induction}

In Case 1 the function on the left of \eqref{sparse-complete} is $h'_Q$. In Case 2,
$h_Q=h'_Q=f_Q^{l,\alpha}$. Therefore combining \eqref{sparse-complete} and \eqref{dense-complete} gives
\begin{equation*}
 \sum_Q\EE_{f_Q^{l,\alpha}}(t,Q)\lesssim_\epsilon
 \Big((Rt)^{\sigma-e(d-\bt)+16\kappa}
 +(Rt)^{\sigma-c_\eta\kappa\sigma/4+6\nu+C\omega}\Big)M_f(R,B_R).
\end{equation*}
There are at most $CR^{2\omega}$ choices of $l$ and at most $(C(1+\log R))^{C/\omega}$ choices of
$\alpha$. The factor $R^{2\omega(p-1)}$ in \eqref{SumoverQlalpha} and the sum over $l$ together cost
$R^{2p\omega}\leq(Rt)^{4p\omega}$. The factor $M^{p-1}$ and the sum over $\alpha$ together cost $M^p$,
a fixed logarithmic power. The amplitude reduction costs another fixed logarithmic power.
After fixing $\eta,\kappa$, choose $\nu>0$, fix the decay orders in the finitely many weight comparisons, and then choose $\omega>0$, so small that
\begin{equation*}
 6\nu+(C+4p)\omega \leq\frac{c_\eta\kappa\sigma}{8},\qquad 4p\omega\leq2\kappa.
\end{equation*}
Let $\beta_\eta=c_\eta\sigma/8$. From \eqref{improved} and \eqref{SumoverQlalpha} we have
\begin{equation}\label{Combine}
 \EE_f(t,B_R)\lesssim_\epsilon
 \Big((Rt)^{\sigma-e(d-\bt)+18\kappa}+(Rt)^{\sigma-\beta_\eta\kappa}\Big)M_f(R,B_R).
\end{equation}
The range $t\leq R^{-1/2}$ was already treated by Proposition~\ref{squarefunction}, only $t>R^{-1/2}$
needs this argument.
\begin{proposition}\label{parameters}
We can choose $\eta,\beta,\bt,K$ and, at each dimension $d$, a dyadic $\kappa=2^{-N(d)}$ such that
$$
 \max\{\sigma-e(d-\bt)+18\kappa,\ \sigma-\beta_\eta\kappa\}\leq\sigma-e(d).
$$
\end{proposition}
\begin{proof}
First choose $\eta$ as in \eqref{Chooseeta}. This fixes $c_\eta$ and $\beta_\eta$. Choose
$$
 0<\beta<\min\{\sigma/4,\beta_\eta/64\}.
$$
If $(\sigma-\beta)/6\geq1$, the base case already proves everything. So we assume
$(\sigma-\beta)/6<1$. Choose 
$$
 0<\bt<(\sigma-\beta)/6.
$$
Thus the base case covers all dimensions in $[0,\bt]$. The later cases are covered by induction.
We want to choose the parameters such that
$$
 e(d)\leq e(d-\bt)-18\kappa,\qquad e(d)\leq\beta_\eta\kappa.
$$
From \eqref{Gainfunction}, we have
$$
 e(d-\bt)=\beta\exp\Big(-\frac{K(d-\bt)}{\bt}\Big)=\exp(K)e(d).
$$
Therefore we want to choose parameters in such a way that
\begin{equation}\label{ChooseKappa}
 \frac{e(d)}{\beta_\eta}\leq\kappa\leq\frac{(e^K-1)e(d)}{18}.
\end{equation}
Choose $K$ so large that
\begin{equation}\label{ChooseK}
 e^K\geq2+\frac{36}{\beta_\eta}.
\end{equation}
At the current $d$, choose a dyadic number $\kappa=2^{-N(d)}$ satisfying
$$
 \frac{e(d)}{\beta_\eta}\leq\kappa<\frac{2e(d)}{\beta_\eta}.
$$
Such a choice is possible, and \eqref{ChooseK} shows that it satisfies \eqref{ChooseKappa}.
Also $\kappa<2\beta/\beta_\eta<1/32$. This proves the proposition. 
\end{proof}

Proposition~\ref{parameters} and \eqref{Combine} prove \eqref{GaininExponent} in the next dimension
interval. The $R^\epsilon$ losses are also handled because the induction is applied finitely many times. Finitely many inductions give \eqref{GaininExponent} at $d=1$. Every collection of  $R^{-1}$-arcs satisfies \eqref{FrostmanExponent} at $d=1$. Hence \eqref{GaininExponent} holds for every $f$ with exponent $\sigma-e(1)<\sigma$, contradicting the definition of $\sigma$. Thus $\sigma=0$.
Taking $t=1$ proves Theorem~\ref{maintheorem}.

\end{proof}

\section{Deduction of Theorem~\ref{mainsq}}

We explain how to deduce the canonical square function estimate
of Theorem~\ref{mainsq} from the multiscale square function
estimate of Theorem~\ref{maintheorem}. The argument is essentially
a repetition of Case 1 of the preceding proof, now with the
advantage that we know $\sigma=0$.

\medskip\noindent
\textbf{A remark on the hypotheses of Theorem~\ref{maintheorem}.}
We first point out that the proof of Theorem~\ref{maintheorem}
only requires the Assouad covering hypothesis
\eqref{covering-bound} for the active canonical arcs. In
particular, we do not need any Assouad covering hypothesis
at scales smaller than the canonical scale.

Indeed, this is precisely the hypothesis used in
Proposition~\ref{squarefunction}. In the definition of $\sigma$
in \eqref{sigma}, we may take the estimate uniformly over
all collections of frequency pieces satisfying this direction
hypothesis, with fixed covering and Fourier support enlargement
constants. The additional counting hypothesis
\eqref{FrostmanExponent} on the smallest arcs is only used
in the intermediate steps of the induction on $d$ and is
automatic when $d=1$.

The important observation is that this formulation is preserved
under the parabolic rescalings in \eqref{Rescale} and
\eqref{rescale2}. Indeed, upon rescaling an arc of length $a$
to the unit arc, the new spatial scale is $R^{1/2}a$, so the
new canonical arcs correspond to arcs of length
\[
 a(R^{1/2}a)^{-1/2}=\sqrt{R^{-1/2}a}\geq R^{-1/2}
\]
in the original coordinates. Thus the required covering
hypothesis is inherited from the original collection.

\medskip\noindent
\textbf{From the multiscale to the canonical square function.}
Let $\delta=R^{-1/2}$ and $p=2+2/s$. We may work with the
parabola over $[0,1]$, treating the other half by reflection.
For any arc $J$ of length at least $\delta$, write
$f_J=\sum_{\theta\subset J}f_\theta$. For dyadic lengths
$\delta\leq b\leq a\leq1$, let
\[
 F(a,b):=\sum_{|I|=a}\int_{\R^2}
 \Big(\sum_{\substack{J\subset I\\|J|=b}}|f_J|^2\Big)^{p/2}.
\]
In this notation, our goal is to prove
\[
 F(1,1)\lesssim_\epsilon F(1,\delta).
\]

First observe that by summing the estimate of
Theorem~\ref{maintheorem} over a finitely overlapping cover
of $\R^2$ by balls, we obtain the corresponding global
estimate. This allows us to dispense with the spatial weights
in the following argument.

Fix an arc $I$ of length $a$. We perform the same parabolic
rescaling as in Case 1, taking $I$ to the unit arc. Each
$\theta\subset I$ becomes an arc of length $\delta/a$.
Thus we may regard the original canonical pieces $f_\theta$
as the \emph{smallest} frequency pieces at the new scale
$S=a/\delta$.

Applying Theorem~\ref{maintheorem} at scale $S$ with $t=b/a$,
undoing the rescaling, and summing over $I$, we obtain, for
every $\eta>0$,
\begin{equation}\label{canonicaliteration}
 F(a,b)\leq C_\eta R^\eta
 \sum_{\sqrt{a\delta}\leq u\leq a}
 F\Big(u,\frac{a\delta}{u}\Big).
\end{equation}
Here and below we suppress harmless dyadic rounding.
Notice that this is precisely the iteration in
\eqref{Rescale}, except that we no longer pay any induction
factor beyond the $R^\eta$ loss.

Fix a small $\kappa>0$. Just as in Case 1, we distinguish
two types of terms on the right hand side of
\eqref{canonicaliteration}.

If $u\geq aR^{-\kappa}$, then each arc of length
$a\delta/u$ contains at most $R^\kappa$ canonical arcs.
Thus by Cauchy--Schwarz, as in Lemma~\ref{Nearendterms},
\begin{align*}
 F\Big(u,\frac{a\delta}{u}\Big)
 &\leq R^{\kappa p/2}\sum_{|K|=u}\int_{\R^2}
 \Big(\sum_{\theta\subset K}|f_\theta|^2\Big)^{p/2}\\
 &\leq R^{\kappa p/2}F(1,\delta).
\end{align*}
We stop the iteration for these terms.

If instead $u<aR^{-\kappa}$, we apply
\eqref{canonicaliteration} again. Since the outer arc length
decreases by a factor of at least $R^\kappa$ at each continuing
step and is always at least $R^{-1/2}$, there are at most
\[
 D=\Big\lceil\frac{1}{2\kappa}\Big\rceil+1
\]
applications of \eqref{canonicaliteration} along any branch.

Starting with $F(1,1)$ and iterating, we therefore obtain
\[
 F(1,1)\leq C_{\eta,D}(\log(2R))^D
 R^{D\eta+\kappa p/2}F(1,\delta).
\]
First choosing $\kappa$ sufficiently small depending on
$\epsilon$, and then $\eta$ sufficiently small depending
on $\kappa$ and $\epsilon$, proves Theorem~\ref{mainsq}.

\section{Acknowledgments} The first author thanks the organizers of the 2026 semester
\textit{Interactions between fractal geometry, harmonic analysis, and dynamics}
at the Institut Mittag-Leffler in Djursholm, Sweden, for the invitation.
During her visit, she met William O'Regan and is grateful to him for explaning the
incidence theorems in \cite{DO25}, which motivated the incidence theorem proved here. The authors also thank Terence
Tao for helpful discussions.

\bigskip
\noindent 
Email address: \texttt{iqra@ucla.edu}, Department of Mathematics, UCLA, Los Angeles, CA 90025, USA\\
\medskip
\noindent
Email address: \texttt{dmal@ucla.edu}, Department of Mathematics, UCLA, Los Angeles, CA 90025, USA\\
\end{document}